\documentclass[11pt,reqno]{amsart}
\usepackage[T1]{fontenc}
\usepackage{amsmath,amssymb,amsthm}
\usepackage[margin=1.08in]{geometry}
\usepackage{enumitem}
\usepackage[colorlinks=true,linkcolor=blue,citecolor=blue,urlcolor=blue]{hyperref}
\newtheorem{theorem}{Theorem}[section]
\newtheorem{lemma}[theorem]{Lemma}
\newtheorem{proposition}[theorem]{Proposition}
\newtheorem{corollary}[theorem]{Corollary}
\theoremstyle{definition}

\newtheorem{example}[theorem]{Example}
\theoremstyle{remark}
\newtheorem{remark}[theorem]{Remark}
\numberwithin{equation}{section}
\newcommand{\N}{\mathbb N}
\newcommand{\Z}{\mathbb Z}
\newcommand{\R}{\mathbb R}
\newcommand{\C}{\mathbb C}
\newcommand{\Prob}{\mathbb P}
\newcommand{\supp}{\operatorname{supp}}
\newcommand{\norm}[1]{\left\|#1\right\|}

\allowdisplaybreaks[2]
\begin{document}
\title[Endpoint convergence and heat summation]{Endpoint convergence and heat summation for scaled two-digit Cantor spectra}
    \author{Wen-Hui Ai}
	\author{Qi-Kun Jiang*}
	\author{Xiao-Jun Lei}
    \address{Key Laboratory of Computing and Stochastic Mathematics (Ministry of Education), School of Mathematics and Statistics, Hunan Normal University, Changsha, Hunan 410081, P.~R.~China}
\email{awhxyz123@163.com(W.H. A)}
\email{jqkmath@163.com(Q.K. J)}
\email{lxjmath@163.com(X.J. L)}
\thanks{Corresponding author: Qi-Kun Jiang. The research is supported in part by the NNSF of China (No. 12371072) and the Hunan Provincial NSF (No. 2024JJ3023).}
\makeatletter
\@namedef{subjclassname@2020}{\textup{2020} Mathematics Subject Classification}
\makeatother
\begin{abstract}
We prove a nonlinear sufficient condition for endpoint convergence of mock Fourier series on two-digit Cantor measures. For even $q\ge4$ and odd $\tau$, put $a=|\tau|\pi/[2(q-1)]$. If $a<\pi/2$ and $\sum_{d\ge1}\sin(aq^{1-d})<1$, the scaled signed system is complete and its Dirichlet, heat and Poisson maximal operators are of weak type $(1,1)$. The sums converge uniformly on continuous functions, strongly in $L^p$ for $1\le p<\infty$, and almost everywhere for every $L^1$ function. The proof combines renewal estimates, Gaussian linearization and subordination.
\end{abstract}
\maketitle

\section{Introduction}
A Borel probability measure $\mu$ on $\mathbb R^d$ is called a \emph{spectral measure} if there is a countable set $\Lambda\subset\mathbb R^d$ such that
\[
 E(\Lambda)=\{e_\lambda(x)=e^{2\pi i\langle\lambda,x\rangle}:\lambda\in\Lambda\}
\]
is an orthonormal basis for $L^2(\mu)$. The set $\Lambda$ is called a \emph{spectrum} of $\mu$. For a measurable set $\Omega$ with $0<|\Omega|<\infty$, spectrality means spectrality of the normalized restriction of Lebesgue measure to $\Omega$. Fuglede's conjecture \cite{Fug74} proposed that such a set is spectral if and only if it tiles Euclidean space by translations. The interplay between Fourier bases and tilings has shaped the subject: Coven and Meyerowitz \cite{CM99} established cyclotomic criteria for integer tilings, and \L{}aba \cite{Lab01,Lab02} proved the conjecture for two intervals and connected the one-dimensional problem with roots of polynomials. Iosevich, Katz and Tao \cite{IKT03} settled the convex planar case. Tao \cite{Tao04} disproved the unrestricted conjecture in dimensions five and higher. The constructions of Kolountzakis and Matolcsi \cite{KM06} and Farkas, Matolcsi and M\'ora \cite{FMM06} give counterexamples to the two implications in every dimension $d\ge3$. In a recent preprint, Zhang \cite[Theorem~1.1]{Zha26} constructs counterexamples to both implications in the plane: bounded finite unions of unit squares, one spectral without tiling and the other tiling without spectrality. For convex bodies, Lev and Matolcsi \cite{LM22} proved the conjecture in every dimension.

Jorgensen and Pedersen \cite{JP98} discovered that singular continuous Cantor measures can admit exponential orthonormal bases. This opened a Fourier theory on supports of Lebesgue measure zero. \L{}aba and Wang \cite{LW02} developed compatible-pair constructions for spectral Cantor measures, while Dutkay and Jorgensen \cite{DJ06} related completeness to transfer operators and dynamical cycles. Dai \cite{Dai12} proved that an equal-weight Bernoulli convolution with positive contraction ratio $\rho\in(0,1)$ is spectral precisely when $\rho$ is the reciprocal of an even integer. The structure of the resulting spectra is considerably richer than the existence question: tree criteria and rescaling are studied in \cite{Dai16}, and Dutkay and Haussermann \cite{DH16} exhibit arithmetic conditions for multiples of the canonical quarter-Cantor spectrum to remain complete. Odd multipliers alone do not guarantee completeness.

Spectrality extends to higher dimensions and nonstationary constructions. Dutkay, Haussermann and Lai \cite{DHL19} proved that integer Hadamard triples generate equal-weight self-affine spectral measures. An, Fu and Lai \cite{AFL19} obtained criteria for spectral Cantor--Moran measures; Li, Miao and Wang \cite{LMW22} studied weak convergence and spectrality of infinite convolutions, including examples with noncompact support; and An and Lai \cite{AL23} established spectrality for product-form Hadamard constructions. These results concern the existence of Fourier bases. The present paper concerns reconstruction by a specified basis: completeness gives $L^2$ convergence, but uniform convergence, $L^1$ norm convergence and almost-everywhere convergence require additional estimates. At the $L^1$ endpoint, a maximal inequality controls the interaction of all levels.

Let $|R|>1$ and let $B\subset\mathbb R$ be a nonempty finite set. Hutchinson's theorem \cite{Hut81} gives a unique probability measure satisfying
\begin{equation}\label{eq:ifs}
 \mu_{R,B}=\frac1{\#B}\sum_{d\in B}(\phi_d)_\#\mu_{R,B},
 \qquad \phi_d(x)=\frac{x+d}{R}.
\end{equation}
Here $(\phi_d)_\#$ denotes push-forward. For $B=\{0,b\}$ with $b\ne0$,
the measure $\mu_{R,\{0,b\}}$ is the distribution of
$b\sum_{j\ge1}R^{-j}\omega_j$, where the $\omega_j$ are independent
and take the values $0$ and $1$ with equal probability. The series
defines a continuous map on the compact digit space $\{0,1\}^{\mathbb N}$.
Since every cylinder has positive probability, the support is
\[
 K_{R,b}:=\supp\mu_{R,\{0,b\}}
 =\left\{b\sum_{j\ge1}R^{-j}\omega_j:
             (\omega_j)_{j\ge1}\in\{0,1\}^{\mathbb N}\right\}.
\]
Put $q=|R|$, fix $\sigma=(\sigma_j)_{j\ge1}\in\{-1,1\}^{\mathbb N}$, and for a nonzero odd integer $\tau$ define
\begin{equation}\label{eq:freq}
 \Gamma_n^\sigma=\left\{\frac{\tau}{2b}\sum_{j=1}^n
       \sigma_jq^j\varepsilon_j:\varepsilon_j\in\{0,1\}\right\},
 \qquad \Gamma^\sigma=\bigcup_{n\ge1}\Gamma_n^\sigma.
\end{equation}
For even $q$, $E(\Gamma^\sigma)$ is orthonormal for every such $\tau$.
Completeness under the hypotheses of our main theorem is proved in
Proposition~\ref{prop:complete}. For $\mu=\mu_{R,\{0,b\}}$ and $f\in L^1(\mu)$, set
\begin{equation}\label{eq:sums}
 \widehat f(\lambda)=\int f(y)e^{-2\pi i\lambda y}\,d\mu(y),
 \qquad S_n^\sigma f(x)=\sum_{\lambda\in\Gamma_n^\sigma}
           \widehat f(\lambda)e^{2\pi i\lambda x}.
\end{equation}
We consider convergence along these $2^n$-term \emph{level sums}, called mock Fourier sums \cite{Str00}. Introduce
\begin{equation}\label{eq:constants}
 a=\frac{|\tau|\pi}{2(q-1)},\qquad
 c=\frac1q+a,\qquad e=\frac{|\tau|\pi}{q-1}=2a.
\end{equation}

Strichartz \cite{Str00,Str06} established uniform convergence for
continuous functions and strong $L^p$ convergence, $1\le p<\infty$,
for the canonical homogeneous systems with even $q\ge4$. His maximal
argument gave almost-everywhere convergence for every $L^1$ function
when $q\ge6$ and left the quarter-Cantor case $q=4$ open
\cite[p.~341]{Str06}. Fu, Tang and Wen \cite[Theorem~5.4]{FTW22} studied
nonstationary generalized Bernoulli convolutions with sequences of odd
frequency multipliers. Taking $p_n=q$, $d_n=1$ and
$q_n=\tau\sigma_n$ in their notation, followed by the spatial rescaling
$x\mapsto bx$, gives our stationary family for $R=q>0$. In this
specialization, their sufficient condition is $c<1$ for uniform and
$L^p$-norm convergence, with the additional condition $e<1$ for
almost-everywhere convergence.

The choice of spectrum matters. Dutkay, Han and Sun \cite{DHS14}
constructed pointwise divergence examples for noncanonical spectra.
Pan and Ai \cite[Theorem~1.1 and Corollary~1.2]{PA23} obtained an
$L^1$ divergence criterion for doubling spectral measures and, for
the quarter-Cantor spectrum $17\Lambda_4$, divergence on a set of
positive measure. For the canonical quarter-Cantor spectrum, Tang
and Wu \cite[Theorem~1.3]{TW26} established a weak-type $(1,1)$
maximal estimate and almost-everywhere convergence for every $L^1$
function. Up to translation, their setting corresponds to $R=q=4$,
$b=2$, $\tau=1$ and $\sigma_j=1$ for all $j$.

We use the terminal-digit averaging method of Tang and Wu
\cite[Proposition~3.1 and Theorem~4.1]{TW26}. In estimating the
Dirichlet kernel, we retain the sine weight $\sin(aq^{1-d})$ for
each gap $d$ between successive digit mismatches and sum products of
these weights through the renewal coefficients $\beta_r$.
The resulting condition \eqref{eq:condition} extends the stationary
convergence range of \cite{FTW22} and gives a weak-type $(1,1)$
maximal estimate for the scaled signed systems it covers.

For positive integral-frequency systems, the preliminary manuscript
\cite[Theorems~1.2 and~4.3]{AJ26} gives uniform and norm convergence
under $c<1$ and almost-everywhere convergence under $e<1$. For a direct
comparison with \cite[Theorem~1.2]{AJ26}, take $R=q=6$, $d=b=3$,
$\tau=3$ and $\sigma_j=1$ for all $j$. The measure and all finite
frequency sets are the same in the two papers. Here $c>1$ and $e>1$,
while \eqref{eq:elementary} holds by Example~\ref{ex:q6tau3}.
Theorem~\ref{thm:main} therefore gives uniform convergence for
continuous functions, $L^p$-norm convergence for $1\le p<\infty$ and
almost-everywhere convergence for every $L^1$ function.
Corollary~\ref{cor:general} gives an explicit convergent basis for
each even $R$ with $|R|\ge4$ and each $b\ne0$, including the
two-digit measures in \cite[Question~4.4]{AJ26}.

Strichartz also asked whether the heat kernel
$\sum_{\lambda\in\Lambda}e^{-t\lambda^2}e^{2\pi i\lambda(x-y)}$
admits estimates analogous to those for the Dirichlet kernel
\cite[p.~343]{Str06}. Squaring the frequency couples its digits and
prevents direct factorization. We separate high and low frequency
digits and use a Gaussian integral to linearize the square within
each low frequency block. The relative errors in the mismatching factors
have a bounded sum, which allows the heat kernel estimate to retain the
same sine weights. Under \eqref{eq:condition}, this gives a weak-type
$(1,1)$ estimate for the heat maximal operator and almost-everywhere
convergence for every $L^1$ function. Subordination gives the
corresponding Poisson estimates for the multiplier $e^{-s|\lambda|}$,
including systems with frequencies of both signs. See
Theorem~\ref{thm:heat}.

\begin{theorem}\label{thm:main}
Suppose that $R$ is an even integer with $q=|R|\ge4$,
$b\in\R\setminus\{0\}$, and $\tau$ is a nonzero odd integer. With
$a=|\tau|\pi/[2(q-1)]$ and $u_d=\sin(aq^{1-d})$, assume
\begin{equation}\label{eq:condition}
 0<a<\frac\pi2,\qquad
 \eta:=\sum_{d=1}^{\infty}\sin\bigl(aq^{1-d}\bigr)<1.
\end{equation}
Set
\begin{equation}\label{eq:renewalbeta}
 M=\frac1{1-\eta},\qquad
 \beta_0=1,\qquad \beta_r=\sum_{d=1}^r u_d\beta_{r-d}\quad(r\ge1).
\end{equation}
For every fixed sign sequence $\sigma$, the set $\Gamma^\sigma$ in \eqref{eq:freq} is a spectrum of $\mu_{R,\{0,b\}}$. Write $\mu=\mu_{R,\{0,b\}}$. Then the following assertions hold for the level sums.
\begin{enumerate}[label=\textup{(\roman*)},leftmargin=*]
\item If a bounded representative of $f\in L^\infty(\mu)$ is continuous at
$x\in K_{R,b}$, then $S_n^\sigma f(x)\to f(x)$.
For $f\in C(K_{R,b})$, convergence is uniform.

\item For $1\le p<\infty$ and $f\in L^p(\mu)$,
$\norm{S_n^\sigma f-f}_p\to0$. Moreover,
$\sup_n\norm{S_n^\sigma}_{L^p\to L^p}\le M$ for $1\le p\le\infty$.

\item The maximal operator $S_*^\sigma f=\sup_{n\ge1}|S_n^\sigma f|$
is of weak type $(1,1)$. More precisely, for every $f\in L^1(\mu)$,
\begin{equation}\label{eq:weakmain}
 \mu\{S_*^\sigma f>t\}\le\frac{C_*}{t}\norm{f}_1
 \quad(t>0),\qquad
 C_*=\left(1+2\sum_{r=1}^\infty
       \sqrt{(r+1)\beta_r}\right)^2<\infty.
\end{equation}
Consequently, $S_n^\sigma f\to f$ almost everywhere for every
$f\in L^1(\mu)$. The maximal operator is bounded on $L^p(\mu)$
for $1<p<\infty$.
\end{enumerate}
All constants are independent of $b$, $\sigma$, and the sign of $R$.
\end{theorem}

\begin{theorem}[Heat and Poisson sums]\label{thm:heat}
Assume the hypotheses of Theorem~\ref{thm:main} and fix any sign
sequence $\sigma$. For $t,s>0$, define
\begin{align}
 H_t^\sigma(x,y)&=\sum_{\lambda\in\Gamma^\sigma}
             e^{-t\lambda^2}e^{2\pi i\lambda(x-y)},
 &T_t^\sigma f(x)&=\int H_t^\sigma(x,y)f(y)\,d\mu(y),
                                                   \label{eq:heatdef}\\
 P_s^\sigma(x,y)&=\sum_{\lambda\in\Gamma^\sigma}
             e^{-s|\lambda|}e^{2\pi i\lambda(x-y)},
 &Q_s^\sigma f(x)&=\int P_s^\sigma(x,y)f(y)\,d\mu(y).
                                                   \label{eq:physicalpoisson}
\end{align}
Both kernel series converge absolutely and uniformly in $x,y$ for each
$t,s>0$. As $t\downarrow0$ and $s\downarrow0$, respectively, the heat
and Poisson sums converge to $f$ at every
continuity point of a bounded representative, uniformly for continuous
$f$, strongly in $L^p(\mu)$ for $1\le p<\infty$, and almost everywhere
for every $f\in L^1(\mu)$.

There is a finite $C_H=C_H(q,|\tau|)$, independent of $b$, $\sigma$ and
the sign of $R$, such that
\begin{gather}
 \sup_{t>0}\norm{T_t^\sigma}_{L^p\to L^p},\quad
 \sup_{s>0}\norm{Q_s^\sigma}_{L^p\to L^p}
                  \le C_HM\qquad(1\le p\le\infty),\label{eq:heatnormmain}\\
 \mu\{T_*^\sigma f>v\}\le\frac{C_HC_*}{v}\norm{f}_1
       \quad(v>0),\qquad Q_*^\sigma f\le T_*^\sigma f,
                                                   \label{eq:heatweakmain}
\end{gather}
where $T_*^\sigma f=\sup_{t>0}|T_t^\sigma f|$ and
$Q_*^\sigma f=\sup_{s>0}|Q_s^\sigma f|$.
Both maximal operators are bounded on $L^p(\mu)$ for $1<p<\infty$.
\end{theorem}

\begin{remark}[Geometry of the condition]\label{rem:range}
For the geometric interpretation, take $R=q>0$ and write
$D=\operatorname{diam}K_{q,b}=|b|/(q-1)$. Each first-level cylinder
is a copy of $K_{q,b}$ scaled by $1/q$ and therefore has diameter
$D/q$. The first nonzero frequency digit in \eqref{eq:freq} is
$\lambda_1=\tau\sigma_1q/(2b)$. The maximal variation of the real
phase $2\pi\lambda_1 x$ within a first-level cylinder is thus
\[
 2\pi|\lambda_1|\frac{D}{q}
 =\frac{|\tau|\pi}{q-1}=2a.
\]
The factors $|b|$ in the cylinder diameter and $|b|^{-1}$ in the
frequency magnitude cancel, which explains why $a$ is independent
of $b$.

At a mismatch followed by $d-1$ matching digits, the remaining
half-phase has absolute value at most $aq^{1-d}$ by
Lemma~\ref{lem:mismatch}. The restriction $a<\pi/2$ allows us to use
the monotonicity of sine to obtain the weight $u_d=\sin(aq^{1-d})$.
Keeping the term $u_1=\sin a$ and using $\sin x\le x$ for the
remaining terms gives $\eta\le\sin a+a/(q-1)$. Hence an elementary
sufficient condition is
\begin{equation}\label{eq:elementary}
 0<a<\frac{\pi}{2},
 \qquad
 \theta:=\sin a+\frac{a}{q-1}<1.
\end{equation}

In particular, the earlier linear condition $c<1$ implies
$a<1-q^{-1}<\pi/2$ and $\theta<a+a/(q-1)=aq/(q-1)<1$, so $c<1$ implies
\eqref{eq:elementary}. Moreover, $\theta$ increases continuously with
$a$ and satisfies $\theta=\sin(1-q^{-1})+q^{-1}<1$ at $a=1-q^{-1}$,
so \eqref{eq:elementary} strictly enlarges the range in $a$ given by
$c<1$. Proposition~\ref{prop:conditiontests} below gives an explicit
sufficient criterion that strictly relaxes $c<1$.
\end{remark}

\begin{proposition}[Explicit sufficient criterion]\label{prop:conditiontests}
Let $q\ge4$ be an even integer and let $\tau$ be a nonzero odd integer. If
\begin{equation}\label{eq:integertest}
 q\ge |\tau|+1+2\sqrt{\frac{|\tau|}{3}},
\end{equation}
then \eqref{eq:elementary} and \eqref{eq:condition} hold, and hence all
conclusions of Theorems~\ref{thm:main} and~\ref{thm:heat} apply. Moreover,
the earlier linear condition $c<1$ implies \eqref{eq:integertest}, and the
implication is strict.
\end{proposition}
\begin{proof}
Since $|\tau|\ge1$, inequality \eqref{eq:integertest} is equivalent to
$|\tau|<q-1$ and $3(q-1-|\tau|)^2\ge 4|\tau|$. If $q=4$, then oddness and
$|\tau|<3$ force $|\tau|=1$, which gives $a=\pi/6<\pi/2$ and
$\theta=1/2+\pi/18<1$.

Assume now $q\ge6$ and \eqref{eq:integertest}. Then $0<a<\pi/2$. Put
$u=1-|\tau|/(q-1)\in(0,1)$, so that $a=\frac{\pi}{2}(1-u)$ and
$\sin a=\cos(\frac{\pi}{2}u)$. If $u\ge 2/5$, then $a\le 3\pi/10$, and
since $q-1\ge5$,
\[
 \theta\le \sin\frac{3\pi}{10}+\frac{3\pi}{50}
 =\frac{1+\sqrt5}{4}+\frac{3\pi}{50}
 <\frac{699}{700}<1.
\]
If $0<u<2/5$, write
$1-\cos(\frac{\pi}{2}u)=2\sin^2(\frac{\pi}{4}u)$. Since $(\sin x)/x$ is
strictly decreasing on $(0,\pi/2)$ and $0<\frac{\pi}{4}u<\frac{\pi}{10}$,
\[
 \frac{1-\sin a}{u^2}
 =\frac{1-\cos(\frac{\pi}{2}u)}{u^2}
 >\frac{1-\cos(\pi/5)}{(2/5)^2}
 =\frac{25(3-\sqrt5)}{16}>\frac{3\pi}{8}.
\]
On the other hand, $3(q-1-|\tau|)^2\ge 4|\tau|$ gives
\[
 u^2=\frac{(q-1-|\tau|)^2}{(q-1)^2}
 \ge\frac{4|\tau|}{3(q-1)^2}
 =\frac{8a}{3\pi(q-1)},
\]
so $1-\sin a>\frac{3\pi}{8}u^2\ge\frac{a}{q-1}$, giving $\theta<1$.
In all cases \eqref{eq:elementary} holds, and therefore
$\eta\le\theta<1$, verifying \eqref{eq:condition}.

Finally, suppose $c=q^{-1}+a<1$. Then $a<1-q^{-1}=(q-1)/q<\pi/2$, so
$|\tau|<q-1$. The strict inequality $3(q-1-|\tau|)^2>4|\tau|$ is
equivalent to
\[
 3\left(1-\frac{2a}{\pi}\right)^2>\frac{8a}{\pi(q-1)}.
\]
Since $a<(q-1)/q$, the right-hand side is strictly less than $8/(\pi q)$.
For $q\ge8$, the left-hand side exceeds $1/3>8/(\pi q)$.
For $q=6$ and $q=4$, it exceeds $16/27>8/(6\pi)$ and
$3/4>8/(4\pi)$, respectively. Thus $c<1$ implies \eqref{eq:integertest}. Conversely, $(q,|\tau|)=(6,3)$ satisfies
\eqref{eq:integertest} with equality while $c=1/6+3\pi/10>1$.
\end{proof}

\begin{corollary}\label{cor:general}
For every even integer $R$ with $|R|\ge4$ and every $b\ne0$, an explicit spectrum of $\mu_{R,\{0,b\}}$ is
\[
 \Lambda_{R,b}=\left\{\frac{|R|}{2b}\sum_{j=0}^{m-1}|R|^j\varepsilon_j:
       m\ge1,\ \varepsilon_j\in\{0,1\}\right\}.
\]
Its level sums converge uniformly for continuous functions, in $L^p$ for $1\le p<\infty$, and almost everywhere for every $L^1$ function. The weak-type constant for the level sums can be chosen uniformly over $b\ne0$ and even $|R|\ge4$. The heat and physical-frequency Poisson sums also have all the convergence properties of Theorem~\ref{thm:heat}.
\end{corollary}
\begin{proof}
Take $\tau=1$ and $\sigma_j=1$ for every $j$. Then
$\Gamma^\sigma=\Lambda_{R,b}$. Since $q\ge4$,
\[
a\le\frac{\pi}{6}<\frac{\pi}{2},
\qquad
\eta\le\sum_{d\ge1}aq^{1-d}
=\frac{\pi q}{2(q-1)^2}
\le\frac{2\pi}{9}<1.
\]
Thus \eqref{eq:condition} holds.

By the composition formula in Lemma~\ref{lem:renewal} and the
estimate $u_d\le aq^{1-d}$, for $r\ge1$ we have
\[
\beta_r
\le
\sum_{m=1}^{r}
\binom{r-1}{m-1}a^mq^{m-r}
=ac^{r-1}.
\]
Since $a\le\pi/6$ and $c\le1/4+\pi/6<1$, the series defining
$C_*$ has a uniform bound independent of $q$ and $b$.

The asserted spectrality, level-sum convergence, and weak-type
estimate follow from Theorem~\ref{thm:main}. The heat and Poisson
convergence assertions follow from Theorem~\ref{thm:heat}.
\end{proof}

The proof associates a weight $u_d$ to the gap $d$ between successive mismatches.
The total weight for a terminal block of length $r$ is the renewal coefficient
$\beta_r$, rather than the linear majorant $ac^{r-1}$. Condition
\eqref{eq:condition} gives exponential decay of these coefficients.
Lemma~\ref{lem:terminal} supplies a weak maximal bound growing linearly in $r$
for convex combinations of prefix-preserving cylinder permutations, extending
the specific averages in \cite[Theorem~4.1]{TW26}. Summing the resulting weak-type bounds against the exponentially
 decaying weights gives the endpoint estimate. Proposition~\ref{prop:complete} independently establishes
completeness by uniform approximation of continuous functions.

Corollary~\ref{cor:general}, together with translation of the digits, provides
a specified convergent basis for every singular equal-weight two-digit
self-similar spectral measure with a common real contraction ratio. This is
an existence statement for a chosen basis, not a classification of convergent
spectra or odd multipliers. The canonical all-positive conclusion follows from
\cite{Str06,TW26} after affine normalization. The added analytic conclusions
concern the scaled systems in \eqref{eq:condition}, including $c\ge1$; they do
not constitute a new spectrality classification. The interval case $|R|=2$
and arbitrary orderings are outside the theorem. Section~\ref{sec:corollaries}
states the scope precisely.

The sufficient condition \eqref{eq:condition} is not a classification of
endpoint convergence. Proposition~\ref{prop:normcriterion} below separates
completeness from uniform kernel bounds: for each of the three summation
families, reconstruction of every $L^1$ function in norm is equivalent to
completeness and a uniform bound for the absolute kernel integrals.
Proposition~\ref{prop:uniformcriterion} gives the corresponding criterion in
$C(K_{R,b})$. These are functional-analytic characterizations, rather than
explicit conditions on $q$ and $\tau$. In the quarter-Cantor case we also
record the finite cycle test for completeness from \cite{DH16}, distinguishing
this arithmetic question from endpoint reconstruction.

Section~2 establishes the affine reductions and kernel estimates. Section~3 proves the level-sum theorem and the heat and Poisson extensions. Section~4 gives the corollaries corresponding to \cite{AJ26,FTW22,TW26}, examples in the enlarged parameter range, the reconstruction criteria, and the precise scope of the results.

\section{Preliminaries}
\begin{lemma}\label{lem:affine}
Let $\mu$ be a Borel probability measure on $\mathbb R$ and let $T(x)=sx+h$ with $s\ne0$. Put $\nu=T_\#\mu$. If finite frequency sets $F_n$ are replaced by $F_n/s$, then their Fourier sum operators satisfy
\[
 S_n^\nu f(Tx)=S_n^\mu(f\circ T)(x).
\]
Furthermore, for $q>1$ and $b\ne0$,
\begin{equation}\label{eq:negative}
 \mu_{-q,\{0,b\}}=(T_h)_\#\mu_{q,\{0,b\}},
 \qquad h=-\frac{bq}{q^2-1},\quad T_h(x)=x+h.
\end{equation}
\end{lemma}
\begin{proof}
The change of variables $z=T(y)$ gives
\[
 \widehat f_\nu(\lambda/s)
 =e^{-2\pi i\lambda h/s}\widehat{(f\circ T)}_\mu(\lambda).
\]
Multiplication by $e^{2\pi i(\lambda/s)T(x)}$ cancels the translation
phase. Summing over $\lambda\in F_n$ proves the operator identity.

For \eqref{eq:negative}, let $(\omega_j)$ be independent fair Bernoulli
digits and set $\eta_j=1-\omega_j$ for odd $j$, and $\eta_j=\omega_j$
for even $j$. The sequence $(\eta_j)$ has the same distribution as
$(\omega_j)$, and
\[
 b\sum_{j\ge1}(-q)^{-j}\omega_j
 =b\sum_{j\ge1}q^{-j}\eta_j
   -b\sum_{\substack{j\ge1\\j\ \mathrm{odd}}}q^{-j}
 =b\sum_{j\ge1}q^{-j}\eta_j-\frac{bq}{q^2-1}.
\]
Taking distributions proves the claim.
\end{proof}
Throughout the paper, the case $R=-q$ reduces to $R=q>0$ by
Lemma~\ref{lem:affine}. The frequency sets are the same for both signs
of $R$, and translation multiplies each exponential by a constant of
modulus one. Pullback by the translation identifies the corresponding
spaces of continuous functions and $L^p$ spaces isometrically. Since the
level, heat, and Poisson kernels depend only on $x-y$, their absolute
kernel integrals are preserved, and the corresponding operators
intertwine with pullback. Thus the spectral and reconstruction
properties, convergence conclusions, and bounds apply to both signs
with the same constants.

Let
$\Omega=\{0,1\}^{\N}$, equipped with fair product probability $\Prob$, and define
\[
 \pi_b(\omega)=b\sum_{j\ge1}q^{-j}\omega_j.
\]
This map pushes $\Prob$ onto $\mu_{q,\{0,b\}}$. It is a homeomorphism onto its image: if the first differing digit is $k$, the absolute difference of images is at least
$|b|q^{-k}(q-2)/(q-1)>0$.
Let $E_n$ denote conditional expectation given the first $n$ coordinates, with $E_0f=\int_\Omega f\,d\Prob$. A length-$n$ cylinder $C_n(\omega)$ has probability $2^{-n}$ and image diameter
\begin{equation}\label{eq:diameter}
 \operatorname{diam}\pi_b(C_n(\omega))=\frac{|b|q^{-n}}{q-1}.
\end{equation}
We identify functions on the support with their pull-backs to $\Omega$.

\begin{lemma}\label{lem:orthogonal}
For every nonzero odd $\tau$ and every $\sigma$, $E(\Gamma^\sigma)$ is an orthonormal set in $L^2(\mu_{q,\{0,b\}})$.
\end{lemma}
\begin{proof}
Distinct finite digit strings, padded with zeros when necessary, give
distinct frequencies: if $m$ is their largest differing index, then
$q^m>\sum_{j<m}q^j$ prevents cancellation of the leading term.
For two distinct frequencies $\lambda,\lambda'$, let $k$ be the
smallest differing index. Then
\[
 bq^{-k}(\lambda-\lambda')=\frac{\tau}{2}(\pm1+qz),
 \qquad z\in\Z.
\]
Since $q$ is even and $\tau$ is odd, the $k$th factor of
\[
 \widehat\mu(\xi)=\int e^{-2\pi i\xi x}\,d\mu(x)
 =\prod_{j\ge1}\frac{1+e^{-2\pi ibq^{-j}\xi}}2
\]
vanishes at $\xi=\lambda-\lambda'$. The product formula follows
from independence of the digits and dominated convergence for the
partial random series. Thus the exponentials are pairwise orthogonal;
each has norm one because $\mu$ is a probability measure.
\end{proof}
The associated Dirichlet kernel is
\begin{equation}\label{eq:kernel}
 D_n^\sigma(z)=\sum_{\lambda\in\Gamma_n^\sigma}e^{2\pi i\lambda z}
   =\prod_{j=1}^n(1+e^{2\pi i\tau\sigma_jq^jz/(2b)}).
\end{equation}
Uniqueness of the digit expansions gives the product formula, and
the definition of $\widehat f$ gives
\[
 S_n^\sigma f(x)=\int D_n^\sigma(x-y)f(y)\,d\mu(y).
\]
Moreover,
\[
 |D_n^\sigma(z)|
 =2^n\prod_{j=1}^n\left|\cos\frac{\pi\tau q^jz}{2b}\right|,
\]
so the absolute kernel is independent of $\sigma$.

More precisely, let $\Gamma_n^+$ and $S_n^+$ denote the all-positive
systems with the same $q,b,\tau$, and set
\[
 c_n=\frac{\tau}{2b}\sum_{\substack{j\le n\\\sigma_j=-1}}q^j,
 \qquad M_cf(x)=e^{2\pi icx}f(x).
\]
Replacing a negative digit by $-\varepsilon=(1-\varepsilon)-1$ gives
\begin{equation}\label{eq:signconjugation}
 \Gamma_n^\sigma=\Gamma_n^+-c_n,\qquad
 S_n^\sigma=M_{-c_n}S_n^+M_{c_n}.
\end{equation}
Since modulation is a surjective isometry, for every $1\le p\le\infty$,
\[
 \|S_n^\sigma\|_{L^p(\mu)\to L^p(\mu)}
 =\|S_n^+\|_{L^p(\mu)\to L^p(\mu)}.
\]
The same equality holds on $C(K_{q,b})$, without condition \eqref{eq:condition}. The modulations depend on $n$, so these identities
alone do not identify the maximal operators or establish sign independence
of completeness or almost-everywhere convergence. Nor do they conjugate the
physical heat and Poisson sums, whose multipliers depend on the actual
frequency.

\begin{lemma}\label{lem:mismatch}
Assume $0<a<\pi/2$. For $x=\pi_b(\omega)$ and $y=\pi_b(\zeta)$, suppose
the first $n$ digits have mismatch set $\{s_1<\cdots<s_m\}\ne\varnothing$.
Put $s_{m+1}=n+1$ and $d_j=s_{j+1}-s_j$. Then
\[
 |D_n^\sigma(x-y)|\le2^n\prod_{j=1}^m u_{d_j}.
\]
When the mismatch set is empty, $|D_n^\sigma(x-y)|\le2^n$.
\end{lemma}
\begin{proof}
Write $\delta_k=\omega_k-\zeta_k$. At a mismatch $s_j$, the
terms with $k<s_j$ in $\sum_kq^{s_j-k}\delta_k$ sum to an even
integer, while $\delta_{s_j}=\pm1$. Since $\tau$ is odd,
\[
 \left|\cos\left(\frac{\pi\tau}{2}
        \sum_{k\ge1}q^{s_j-k}\delta_k\right)\right|
 =\left|\sin\left(\frac{\pi\tau}{2}
        \sum_{k>s_j}q^{s_j-k}\delta_k\right)\right|.
\]
The digits between $s_j$ and $s_{j+1}$ agree. With the convention
$s_{m+1}=n+1$, this also applies to the last mismatch, regardless
of the digits after level $n$. Consequently,
\[
 \left|\frac{\pi\tau}{2}
        \sum_{k>s_j}q^{s_j-k}\delta_k\right|
 \le\frac{\pi|\tau|}{2}\sum_{k\ge s_{j+1}}q^{s_j-k}
 =aq^{1-d_j}\le a<\frac\pi2.
\]
Monotonicity of sine on $[0,\pi/2]$ bounds this factor by $u_{d_j}$.
Bounding all other cosine factors by one yields
\begin{equation}\label{eq:mismatch}
 |D_n^\sigma(x-y)|\le2^n\prod_{j=1}^m u_{d_j}.
\end{equation}
The same argument gives $|D_n^\sigma(x-y)|\le2^n$ when there are
no mismatches.
\end{proof}

We continue to identify functions on the support with their pull-backs
to $\Omega$. For $S\subseteq\{1,\ldots,n\}$, let $\rho_{n,S}$ flip
exactly the coordinates in $S$ and leave the others fixed. Since the
coordinates are independent and take the values $0$ and $1$ with equal
probability, each $\rho_{n,S}$ preserves the product probability
$\mathbb P$.

For a nonempty set $S=\{s_1<\cdots<s_m\}$, set $s_{m+1}=n+1$ and
\[
v_{n,S}=\prod_{j=1}^{m}u_{s_{j+1}-s_j}.
\]
For fixed $\omega\in\Omega$, the digit strings whose mismatch set with
$\omega$ among the first $n$ coordinates is exactly $S$ form the
cylinder $C_n(\rho_{n,S}\omega)$. Following the cylinder decomposition
argument of Tang and Wu \cite[Section~2.3 and Proposition~3.1]{TW26},
Lemma~\ref{lem:mismatch} gives, for $S\ne\varnothing$,
\begin{equation}\label{eq:cylinder-mismatch}
\begin{aligned}
&\int_{C_n(\rho_{n,S}\omega)}
\left|D_n^\sigma\bigl(\pi_b(\omega)-\pi_b(\zeta)\bigr)\right|
|f(\zeta)|\,d\mathbb P(\zeta)\\
&\qquad\le
2^nv_{n,S}
\int_{C_n(\rho_{n,S}\omega)}
|f(\zeta)|\,d\mathbb P(\zeta)
=
v_{n,S}(E_n|f|)(\rho_{n,S}\omega).
\end{aligned}
\end{equation}
For the empty mismatch set, Lemma~\ref{lem:mismatch} gives
\begin{equation}\label{eq:cylinder-match}
\int_{C_n(\omega)}
\left|D_n^\sigma\bigl(\pi_b(\omega)-\pi_b(\zeta)\bigr)\right|
|f(\zeta)|\,d\mathbb P(\zeta)
\le E_n|f|(\omega).
\end{equation}
Decomposing the integral according to the mismatch sets therefore yields
\[
|S_n^\sigma f|(\omega)
\le E_n|f|(\omega)
+\sum_{S\ne\varnothing}
v_{n,S}(E_n|f|)(\rho_{n,S}\omega).
\]

For fixed $r=n-\min S+1$, the successive gaps
\[
d_j=s_{j+1}-s_j,\qquad 1\le j\le m,
\]
are in bijection with the compositions of $r$ into positive integers.
By the composition formula in Lemma~\ref{lem:renewal},
\[
\sum_{\min S=n-r+1}v_{n,S}
=
\sum_{m=1}^{r}
\ \sum_{\substack{d_1+\cdots+d_m=r\\d_j\ge1}}
u_{d_1}\cdots u_{d_m}
=\beta_r.
\]
Since $0<a<\pi/2$, we have $u_d>0$ and hence $\beta_r>0$. Define
\[
V_n^{(r)}f
=\frac1{\beta_r}
\sum_{\min S=n-r+1}
v_{n,S}(E_nf)\circ\rho_{n,S}.
\]
Grouping the nonempty mismatch sets by $r=n-\min S+1$ gives
\begin{equation}\label{eq:dom}
|S_n^\sigma f|
\le E_n|f|+\sum_{r=1}^{n}\beta_rV_n^{(r)}|f|.
\end{equation}

Moreover,
\[
\frac{v_{n,S}}{\beta_r}\ge0,
\qquad
\sum_{\min S=n-r+1}\frac{v_{n,S}}{\beta_r}=1.
\]
For every set $S$ in this sum, $\rho_{n,S}$ preserves the first
$n-r$ coordinates. Thus $V_n^{(r)}$ is a convex combination of the
operators specified in Lemma~\ref{lem:terminal}, and satisfies its
hypotheses.

\begin{lemma}\label{lem:renewal}
Assume $0<a<\pi/2$ and define $\beta_r$ by the recurrence in
\eqref{eq:renewalbeta}. Then
\[
\beta_r
=\sum_{m=1}^{r}
\ \sum_{\substack{d_1+\cdots+d_m=r\\d_j\ge1}}
u_{d_1}\cdots u_{d_m}\quad(r\ge1).
\]
If also $\eta<1$, then $\sum_{r\ge0}\beta_r=(1-\eta)^{-1}=M$, and
$\beta_r$ decays exponentially. In particular, for
$T_m=\sum_{r=m+1}^{\infty}\beta_r$,
\[
T_m\longrightarrow0\quad(m\to\infty),
\qquad
\sum_{r\ge1}\sqrt{(r+1)\beta_r}<\infty.
\]
\end{lemma}

\begin{proof}
Set $U(z)=\sum_{d\ge1}u_dz^d$ and $B(z)=\sum_{r\ge0}\beta_rz^r$.
As an identity of formal power series, the recurrence gives
\[
 B(z)=1+U(z)B(z)=\frac1{1-U(z)}=\sum_{m\ge0}U(z)^m.
\]
Comparing coefficients proves the composition formula. Since all
coefficients are nonnegative, Tonelli's theorem then gives
\[
 \sum_{r\ge0}\beta_rt^r=\sum_{m\ge0}U(t)^m
 =\frac1{1-U(t)}
\]
whenever $t\ge0$ and $U(t)<1$. At $t=1$ this is the asserted
identity $\sum_r\beta_r=M$.

The bound $u_d\le aq^{1-d}$ shows that $U$ is analytic in $|z|<q$.
Since $U(1)=\eta<1$, continuity gives $z_0\in(1,q)$ with $U(z_0)<1$.
Hence
\begin{equation}\label{eq:renewalexponential}
 \sum_{r\ge0}\beta_rz_0^r=\frac1{1-U(z_0)},\qquad
 \beta_r\le\frac{z_0^{-r}}{1-U(z_0)}.
\end{equation}
Both the convergence of $T_m$ to zero and the summability of
$\sqrt{(r+1)\beta_r}$ follow from this exponential bound.
\end{proof}
For clarity, the summability statement has an exact converse for these
nonnegative coefficients. If only $0<a<\pi/2$ is assumed and $\beta_r$
is defined by \eqref{eq:renewalbeta}, the composition formula and
Tonelli's theorem give, allowing the value $+\infty$,
\begin{equation}\label{eq:renewaliff}
\sum_{r\ge0}\beta_r=\sum_{m\ge0}\eta^m,
\qquad
\sum_{r\ge0}\beta_r<\infty
\ \Longleftrightarrow\ \eta<1.
\end{equation}
This criterion concerns the summability of the coefficient majorant.
It does not by itself imply that $\eta<1$ is necessary for convergence
of the Fourier sums, since the estimate from the actual kernel to the
majorant is one-sided.

\section{Proof of the main theorem}

\subsection{Approximation and completeness}

\begin{proposition}\label{prop:approx}
Assume \eqref{eq:condition}. For every $n\ge1$ and $x\in K_{q,b}$,
\begin{equation}\label{eq:mass}
\int D_n^\sigma(x-y)\,d\mu(y)=1.
\end{equation}
Moreover,
\begin{equation}\label{eq:row}
\sup_{x\in K_{q,b}}
\int|D_n^\sigma(x-y)|\,d\mu(y)\le M.
\end{equation}
For $n\ge k\ge1$,
\begin{equation}\label{eq:tail}
\sup_{\omega\in\Omega}
\int_{y\notin\pi_b(C_k(\omega))}
|D_n^\sigma(\pi_b(\omega)-y)|\,d\mu(y)
\le T_{n-k}.
\end{equation}
\end{proposition}

\begin{proof}
Since $0\in\Gamma_n^\sigma$, Lemma~\ref{lem:orthogonal} gives
$\widehat\mu(0)=1$ and
$\widehat\mu(\lambda)=0$ for every
$\lambda\in\Gamma_n^\sigma\setminus\{0\}$. Therefore
\[
\int D_n^\sigma(x-y)\,d\mu(y) = \sum_{\lambda\in\Gamma_n^\sigma} e^{2\pi i\lambda x}\widehat\mu(\lambda) = 1,
\]
which proves \eqref{eq:mass}.

Fix $\omega\in\Omega$ and put $x=\pi_b(\omega)$. Since $\mu=(\pi_b)_\#\mathbb P$, decomposing $\Omega$ into the
cylinders $C_n(\rho_{n,S}\omega)$ and applying
\eqref{eq:cylinder-match} and \eqref{eq:cylinder-mismatch}
with $f\equiv1$, we obtain
\[
\int|D_n^\sigma(x-y)|\,d\mu(y)
\le 1+\sum_{S\ne\varnothing}v_{n,S}
=1+\sum_{r=1}^{n}\beta_r
\le M.
\]
Since the bound is independent of $\omega$, this proves
\eqref{eq:row}.

For \eqref{eq:tail}, the injectivity of $\pi_b$ implies that
$y\notin\pi_b(C_k(\omega))$ precisely when its digit string differs
from $\omega$ in at least one of the first $k$ coordinates. Thus, for
$n\ge k$, only nonempty mismatch sets $S$ satisfying $\min S\le k$
contribute. Equivalently,
\[
r=n-\min S+1\ge n-k+1.
\]
Applying \eqref{eq:cylinder-mismatch} with $f\equiv1$ and grouping
these sets by $r$ gives
\[
\int_{y\notin\pi_b(C_k(\omega))}
|D_n^\sigma(x-y)|\,d\mu(y)
\le \sum_{r=n-k+1}^{n}\sum_{\min S=n-r+1}v_{n,S}
= \sum_{r=n-k+1}^{n}\beta_r
\le T_{n-k}.
\]
Taking the supremum over $\omega\in\Omega$ proves
\eqref{eq:tail}.
\end{proof}

\begin{proposition}[Completeness]\label{prop:complete}
Under the hypotheses of Theorem~\ref{thm:main}, the set
$\Gamma^\sigma$ in \eqref{eq:freq} is a spectrum of
$\mu_{R,\{0,b\}}$ for every fixed $\sigma$.
\end{proposition}

\begin{proof}
By Lemma~\ref{lem:affine}, it suffices to consider $R=q$.
Write $\mu=\mu_{q,\{0,b\}}$ and $K=K_{q,b}$. Orthogonality is
given by Lemma~\ref{lem:orthogonal}. We prove completeness by
uniformly approximating continuous functions with the level sums.

Fix $g\in C(K)$ and $\varepsilon>0$. Uniform continuity and
\eqref{eq:diameter} give $k$ such that the oscillation of $g$ on
every level-$k$ cylinder is less than $\varepsilon$. For
$x=\pi_b(\omega)$ and $n\ge k$, the mass identity gives
\[
 S_n^\sigma g(x)-g(x)
 =\int D_n^\sigma(x-y)\bigl(g(y)-g(x)\bigr)\,d\mu(y).
\]
Split the integral over $\pi_b(C_k(\omega))$ and its complement.
By \eqref{eq:row} and \eqref{eq:tail},
\[
 \|S_n^\sigma g-g\|_{C(K)}
 \le M\varepsilon+2\|g\|_\infty T_{n-k}.
\]
First let $n\to\infty$, with $k$ fixed, and then let
$\varepsilon\downarrow0$. Thus $S_n^\sigma g\to g$ uniformly,
and hence in $L^2(\mu)$. Each sum lies in the span of
$E(\Gamma^\sigma)$, so its closed span contains $C(K)$.
Density of $C(K)$ in $L^2(\mu)$ proves completeness.
\end{proof}

\begin{proof}[Proof of Theorem~\ref{thm:main}\textup{(i), (ii)}]
\smallskip
\noindent\emph{Part (i).}
Let $f$ be a bounded representative that is continuous at
$x=\pi_b(\omega)\in K_{q,b}$. Given $\varepsilon>0$, the cylinder
diameter formula \eqref{eq:diameter} allows us to choose $k$
sufficiently large that
\[
|f(y)-f(x)|<\varepsilon
\qquad\text{for all }y\in\pi_b(C_k(\omega)).
\]
The same argument as in the proof of Proposition~\ref{prop:complete},
using \eqref{eq:mass}, \eqref{eq:row} and \eqref{eq:tail}, gives
\[
|S_n^\sigma f(x)-f(x)|
\le M\varepsilon+2\|f\|_\infty T_{n-k}
\qquad(n\ge k).
\]
Here the essential bound also controls $|f(x)|$, since $f$ is
continuous at $x$ and $\mu$ has full support on $K_{q,b}$. Keeping
$k$ fixed, letting $n\to\infty$ and then letting
$\varepsilon\downarrow0$, we obtain
\[
S_n^\sigma f(x)\longrightarrow f(x).
\]

For the uniform convergence assertion, the proof of
Proposition~\ref{prop:complete} has already shown that
\[
\|S_n^\sigma f-f\|_{C(K_{q,b})}\longrightarrow0
\qquad\text{for every }f\in C(K_{q,b}).
\]
This proves both assertions in part~(i).

\smallskip
\noindent\emph{Part (ii).}
We first prove the uniform operator bound. Since
\[
D_n^\sigma(y-x)=\overline{D_n^\sigma(x-y)},
\]
the absolute kernel is symmetric in $x,y$. Thus \eqref{eq:row}
bounds both its row and column integrals by $M$.

For $f\in L^\infty(\mu)$,
\[
|S_n^\sigma f(x)|
\le \|f\|_\infty
\int|D_n^\sigma(x-y)|\,d\mu(y)
\le M\|f\|_\infty.
\]
For $f\in L^1(\mu)$, Tonelli's theorem gives
\[
\|S_n^\sigma f\|_1
\le \int |f(y)|
\left(\int|D_n^\sigma(x-y)|\,d\mu(x)\right)d\mu(y)
\le M\|f\|_1.
\]

If $1<p<\infty$, H\"older's inequality and the row estimate yield
\[
|S_n^\sigma f(x)|^p
\le M^{p-1}
\int|D_n^\sigma(x-y)|\,|f(y)|^p\,d\mu(y).
\]
Integrating with respect to $x$ and applying the column estimate,
we obtain
\[
\|S_n^\sigma f\|_p^p\le M^p\|f\|_p^p.
\]
Consequently, the uniform operator bound in part~(ii) holds:
\[
\sup_{n\ge1}
\|S_n^\sigma\|_{L^p(\mu)\to L^p(\mu)}
\le M
\qquad(1\le p\le\infty).
\]
The same argument applies to any Hermitian kernel with uniformly
bounded absolute row integrals.

It remains to prove norm convergence for $1\le p<\infty$. Continuous
functions are dense in $L^p(\mu)$. For $g\in C(K_{q,b})$, the
operator bound gives
\[
\|S_n^\sigma f-f\|_p
\le \|S_n^\sigma(f-g)\|_p
   +\|S_n^\sigma g-g\|_p+\|g-f\|_p
\le (M+1)\|f-g\|_p+\|S_n^\sigma g-g\|_p.
\]
By the uniform convergence in part~(i) and the fact that $\mu$ is a
probability measure, the last term tends to zero. Therefore,
\[
\limsup_{n\to\infty}\|S_n^\sigma f-f\|_p
\le (M+1)\|f-g\|_p.
\]
Approximating $f$ by continuous functions proves
\[
\|S_n^\sigma f-f\|_p\longrightarrow0
\qquad(1\le p<\infty).
\]
This completes part~(ii).
\end{proof}

\subsection{The maximal inequality and almost-everywhere convergence}
The following extension of \cite[Theorem~4.1]{TW26} uses cancellation outside the terminal-digit window.

\begin{lemma}\label{lem:terminal}
Fix $r\ge1$. For each $n\ge r$, let $V_n$ be a convex combination of operators $(E_nf)\circ\rho$, where $\rho$ is a permutation of length-$n$ cylinders preserving the first $n-r$ digits. The permutations and coefficients may depend on $n$. Then
\begin{equation}\label{eq:terminalweak}
 \Prob\{\sup_{n\ge r}V_n|f|>t\}
 \le\frac{4(r+1)}t\norm{f}_1\qquad(t>0).
\end{equation}
\end{lemma}
\begin{proof}
Put $h=|f|$ and $\alpha=t/4$. Each $V_n$ is positive, preserves
integrals, and is a contraction on $L^\infty$, since the cylinder
permutations preserve $\mathbb P$. If $\|h\|_1>\alpha$, the claimed
bound follows from $\mathbb P(\Omega)=1$.

Assume $\|h\|_1\le\alpha$. Let $\mathcal J$ be the disjoint family of
first stopping cylinders on which the average $h_J$ of $h$ exceeds
$\alpha$, and put $O=\bigcup_{J\in\mathcal J}J$. Since $\|h\|_1\le\alpha$,
every $J\in\mathcal J$ has length at least $1$, and its parent cylinder
has average at most $\alpha$, giving $h_J\le2\alpha$. By martingale
convergence, $h\le\alpha$ almost everywhere on $O^c$. Define
\[
 b_J=(h-h_J)\mathbf 1_J,\qquad g=h-\sum_{J\in\mathcal J}b_J.
\]
Then $0\le g\le2\alpha$ almost everywhere, and
\[
 \mathbb P(O)\le\frac{\|h\|_1}{\alpha},\qquad
 \int b_J\,d\mathbb P=0,\qquad
 \sum_{J\in\mathcal J}\|b_J\|_1
 \le2\sum_{J\in\mathcal J}\int_J h\,d\mathbb P
 \le2\|h\|_1.
\]

If $J$ has length $k(J)$, then $V_nb_J=0$ for $n<k(J)$ by the
zero mean of $b_J$. For $n\ge k(J)+r$, each permutation in $V_n$
preserves the first $k(J)$ digits, so $V_nb_J$ is supported on $J$.
Thus on $O^c$ each $b_J$ can contribute for at most $r$ values of $n$.
Since the series converges in $L^1$ and each $V_n$ is an $L^1$
contraction, positivity and Tonelli's theorem give
\[
 \int_{O^c}\sup_{n\ge r}
 \left|V_n\sum_{J\in\mathcal J}b_J\right|\,d\mathbb P
 \le r\sum_{J\in\mathcal J}\|b_J\|_1
 \le2r\|h\|_1.
\]
Finally, $\sup_{n\ge r}|V_ng|\le2\alpha=t/2$ almost everywhere. Hence Markov's
inequality gives
\[
 \mathbb P\left\{\sup_{n\ge r}V_nh>t\right\}
 \le \mathbb P(O)+\frac{2}{t}\,2r\|h\|_1
 \le \frac{4(r+1)}{t}\|f\|_1.
\]
\end{proof}

\begin{lemma}\label{lem:sum}
Let $U_jf$ be nonnegative measurable functions satisfying
\[
 \Prob\{U_jf>t\}\le \frac{C_j}{t}\norm{f}_1\qquad(t>0).
\]
If $w_j>0$, $C_j>0$, and $H=\sum_j\sqrt{w_jC_j}<\infty$, then
\[
 \Prob\left\{\sum_jw_jU_jf>t\right\}
 \le\frac{H^2}{t}\norm{f}_1.
\]
\end{lemma}
\begin{proof}
Set $\delta_j = \sqrt{w_j C_j} / H$. Since $\sum_j \delta_j = 1$, we have
\[
\left\{ \sum_j w_j U_j f > t \right\}
\subseteq
\bigcup_j \{ w_j U_j f > t \delta_j \}.
\]
By the union bound and the weak-type hypothesis,
\begin{align*}
\mathbb P\left\{ \sum_j w_j U_j f > t \right\}
&\le
\sum_j \mathbb P\left\{ U_j f > \frac{t\delta_j}{w_j} \right\} \\
&\le
\sum_j \frac{w_j C_j}{t\delta_j} \|f\|_1
=
\frac{H \|f\|_1}{t} \sum_j \sqrt{w_j C_j}
=
\frac{H^2}{t} \|f\|_1.
\end{align*}
\end{proof}

\begin{proof}[Proof of Theorem~\ref{thm:main}(iii)]
Set
\[
M_0f=\sup_{n\ge1}E_n|f|,
\qquad
M_rf=\sup_{n\ge r}V_n^{(r)}|f|
\quad(r\ge1).
\]
Doob's maximal inequality and Lemma~\ref{lem:terminal} give, for
every $t>0$,
\[
\mathbb P\{M_0f>t\}
\le\frac{\|f\|_1}{t},
\qquad
\mathbb P\{M_rf>t\}
\le\frac{4(r+1)}{t}\|f\|_1
\quad(r\ge1).
\]

Taking the supremum over $n$ in \eqref{eq:dom}, we obtain
\[
S_*^\sigma f
\le M_0f+\sum_{r\ge1}\beta_rM_rf.
\]
Applying Lemma~\ref{lem:sum} with
\[
w_0=C_0=1,
\qquad
w_r=\beta_r,
\qquad
C_r=4(r+1)\quad(r\ge1),
\]
we conclude that
\[
\mu\{S_*^\sigma f>t\}
\le\frac{C_*}{t}\|f\|_1,
\]
where
\[
C_*=
\left(1+2\sum_{r\ge1}\sqrt{(r+1)\beta_r}\right)^2
<\infty.
\]
The finiteness of $C_*$ follows from Lemma~\ref{lem:renewal}.

Moreover, Proposition~\ref{prop:approx} gives
\[
S_*^\sigma f\le M\|f\|_\infty.
\]
Since $S_*^\sigma$ is sublinear, the Marcinkiewicz interpolation
theorem applied to the weak $(1,1)$ and strong $(\infty,\infty)$
bounds shows that $S_*^\sigma$ is bounded on $L^p(\mu)$ for
$1<p<\infty$.

We now deduce the almost-everywhere convergence. For $f\in L^1(\mu)$,
choose a representative that is finite almost everywhere and set
\[
Lf(x)=\limsup_{n\to\infty}|S_n^\sigma f(x)-f(x)|.
\]
Let $g\in C(K_{q,b})$. By Theorem~\ref{thm:main}(i),
$S_n^\sigma g\to g$ uniformly. Hence
\[
Lf\le S_*^\sigma(f-g)+|f-g|.
\]
For every $t>0$, the weak-type estimate \eqref{eq:weakmain} and
Markov's inequality give
\begin{align*}
\mu\{Lf>t\}
&\le
\mu\left\{S_*^\sigma(f-g)>\frac{t}{2}\right\}
+\mu\left\{|f-g|>\frac{t}{2}\right\}\\
&\le
\frac{2(C_*+1)}{t}\|f-g\|_1.
\end{align*}
Continuous functions are dense in $L^1(\mu)$, so the right-hand side
can be made arbitrarily small by choosing $g$ sufficiently close to
$f$ in $L^1(\mu)$. Thus $\mu\{Lf>t\}=0$ for every $t>0$.
Taking $t=1/m$, where $m\ge1$, yields $Lf=0$ almost everywhere.
Therefore,
\[
S_n^\sigma f(x)\longrightarrow f(x)
\qquad\text{for }\mu\text{-almost every }x.
\]

Finally, since $\mu$ is a probability measure,
$L^p(\mu)\subseteq L^1(\mu)$ for $1\le p\le\infty$. The
almost-everywhere convergence therefore holds for every
$f\in L^p(\mu)$ in this range.
\end{proof}

\subsection{Heat and Poisson summation}
Recall from \eqref{eq:heatdef}--\eqref{eq:physicalpoisson} that for
$t,s>0$, the heat and Poisson kernels associated with $\Gamma^\sigma$
are given by
\[
 H_t^\sigma(x,y)=\sum_{\lambda\in\Gamma^\sigma}
             e^{-t\lambda^2}e^{2\pi i\lambda(x-y)},
 \qquad
 P_s^\sigma(x,y)=\sum_{\lambda\in\Gamma^\sigma}
             e^{-s|\lambda|}e^{2\pi i\lambda(x-y)},
\]
with corresponding integral operators $T_t^\sigma$ and $Q_s^\sigma$.

Write $\kappa=|\tau|/(2|b|)$ and
$\ell_j=\frac{\tau}{2b}\sigma_jq^j$. Thus $\Gamma_n^\sigma$ consists of the sums
$\sum_{j=1}^n\ell_j\varepsilon_j$.
For $n\ge1$ and $x=\pi_b(\omega)$, $y=\pi_b(\zeta)$, define
\[
 \mathcal D_n(x,y)=2^n\prod_{j=1}^m u_{s_{j+1}-s_j},
 \qquad s_{m+1}=n+1,
\]
where $\{s_1<\cdots<s_m\}$ is the mismatch set among the first $n$
coordinates. An empty product is one, and $\mathcal D_0(x,y)=1$.
This is the positive majorant used in \eqref{eq:mismatch}, rather than
the absolute value of the Dirichlet kernel itself.

\begin{lemma}[Gaussian block estimate]\label{lem:heatkernel}
Suppose $0<a<\pi/2$. There exists a finite constant $C_H=C_H(q,|\tau|)$,
independent of $b$ and $\sigma$, such that
\begin{equation}\label{eq:heatmajorant}
 |H_t^\sigma(x,y)|\le C_H\mathcal D_{n(t)}(x,y),\qquad
 n(t)=\max\left\{0,
   \left\lfloor\frac{\log(1/(\kappa\sqrt t))}{\log q}\right\rfloor
                        \right\}.
\end{equation}
Moreover, the series defining $H_t^\sigma(x,y)$ converges absolutely and
uniformly in $x,y$, locally uniformly for $t>0$.
\end{lemma}

\begin{proof}
Since $q\ge4$, any $\lambda\in\Gamma^\sigma$ with highest nonzero digit
$m\ge1$ satisfies
\begin{equation}\label{eq:heatfrequencylower}
 |\lambda|
 \ge\kappa\left(q^m-\sum_{j=1}^{m-1}q^j\right)
 =\kappa\left(q^m-\frac{q^m-q}{q-1}\right)
 \ge\frac{1}{2}\kappa q^m,
\end{equation}
and there are $2^{m-1}$ such frequencies. Thus, for any $t_0>0$ and
$t\ge t_0$,
\[
 \sum_{\lambda\in\Gamma^\sigma}e^{-t\lambda^2}
 \le 1+\sum_{m\ge1}2^{m-1}e^{-t_0\kappa^2q^{2m}/4}<\infty,
\]
which yields absolute and uniform convergence of $H_t^\sigma(x,y)$ in
$x,y$, locally uniformly for $t>0$. Note also that for $k\ge2$ we have
$q^{2(k-1)}/8\ge 16^{k-1}/8\ge 2(k-1)$. Since $\exp(2)>6$,
\[
 1+\sum_{k\ge1}2^{k-1}\exp\bigl(-q^{2(k-1)}/8\bigr)
 <2+\sum_{k\ge2}\bigl(2\exp(-2)\bigr)^{k-1}
 <2+\sum_{k\ge2}3^{-(k-1)}
 =\frac{5}{2}<3.
\]
For $t>\kappa^{-2}$ we have $n(t)=0$ and $t\kappa^2q^{2m}/4>q^{2(m-1)}/8$,
so the preceding estimate gives $|H_t^\sigma(x,y)|<3$.

Assume now $0<t\le\kappa^{-2}$ and write $n=n(t)$, so that
$q^{-1}<\kappa q^n\sqrt t\le1$. Set $\Gamma_0^\sigma=\{0\}$.
Splitting each frequency after digit $n$ gives a unique decomposition
$\Gamma^\sigma=\mathcal L_n+\Gamma_n^\sigma$, where $\mathcal L_n$
consists of finite frequency sums over $j>n$. For a fixed high-frequency tail $L$, write $z=x-y$ and expand
\[
 e^{-t(L+\lambda)^2}
 =e^{-tL^2}e^{-2tL\lambda}e^{-t\lambda^2}.
\]
Applying the Gaussian Fourier identity to the last factor gives
\[
 e^{-t\lambda^2}=(4\pi t)^{-1/2}
          \int_{\R}e^{-v^2/(4t)}e^{iv\lambda}\,dv .
\]
Inside this integral the exponent is linear in
$\lambda=\sum_{j=1}^n\ell_j\varepsilon_j$. The sum over the low digits
is finite, so we may take it inside the integral. Summing each
$\varepsilon_j$ independently over $\{0,1\}$ gives
\begin{equation}\label{eq:gaussianblock}
 B_{t,L,n}(z)
 :=\sum_{\lambda\in\Gamma_n^\sigma}e^{-t(L+\lambda)^2}e^{2\pi i\lambda z}
 =\frac{e^{-tL^2}}{\sqrt{4\pi t}}\int_{\R}e^{-v^2/(4t)}
   \prod_{j=1}^n\bigl(1+e^{\gamma_j+2\pi i\ell_j z}\bigr)\,dv,
\end{equation}
where $\gamma_j=(-2tL+iv)\ell_j$, and then
$H_t^\sigma(x,y)=\sum_{L\in\mathcal L_n}e^{2\pi iLz}B_{t,L,n}(z)$.

For any $\gamma\in\C$, $|e^\gamma-1|=\bigl|\int_0^1 \gamma e^{r\gamma}\,dr\bigr|\le |\gamma|e^{|\operatorname{Re}\gamma|}$, hence
\begin{equation}\label{eq:heatfactor}
 \frac12|1+e^{\gamma+i\psi}|\le e^{|\operatorname{Re}\gamma|},
 \qquad
 \frac12|1-e^{\gamma+i\vartheta}|
 \le e^{|\operatorname{Re}\gamma|}\left(\left|\sin\frac{\vartheta}{2}\right|+\frac{|\gamma|}{2}\right)
 \quad(\psi,\vartheta\in\R).
\end{equation}
Let $\{s_1<\cdots<s_m\}$ be the mismatch set of $x=\pi_b(\omega)$ and
$y=\pi_b(\zeta)$ in the first $n$ digits (possibly empty), with
$s_{m+1}=n+1$ and $d_j=s_{j+1}-s_j$. At each mismatch $s_j$, put
\[
 \vartheta_j=\pi\tau\sigma_{s_j}
     \sum_{k>s_j}q^{s_j-k}(\omega_k-\zeta_k).
\]
The phase decomposition in the proof of Lemma~\ref{lem:mismatch}
gives $e^{2\pi i\ell_{s_j}z}=-e^{i\vartheta_j}$ and
$|\sin(\vartheta_j/2)|\le u_{d_j}$. By concavity of sine on
$[0,a]$, $u_d\ge(\sin a)q^{1-d}$, so
\[
 \frac{|\gamma_{s_j}|}{2u_{d_j}}
 \le\frac{\kappa q^{s_j}(2t|L|+|v|)}{2(\sin a)q^{1-d_j}}
 =\frac{\kappa(2t|L|+|v|)}{2\sin a}\,q^{s_{j+1}-1}.
\]
Since $q\ge4$ and the indices $s_{j+1}-1$ are distinct in $\{1,\ldots,n\}$,
\[
 \sum_{j=1}^m q^{s_{j+1}-1}
 \le\sum_{j=1}^n q^j
 =\frac{q^{n+1}-q}{q-1}
 \le 2q^n.
\]
Hence $\sum_{j=1}^n|\operatorname{Re}\gamma_j|\le 4t|L|\kappa q^n$ and
$\sum_{j=1}^m |\gamma_{s_j}|/(2u_{d_j})\le (2t|L|+|v|)\kappa q^n/\sin a$.
To see how the mismatch weights survive the perturbation, factor
$u_{d_j}$ out of the bound in \eqref{eq:heatfactor} at each mismatch.
At all other digits use the first inequality in \eqref{eq:heatfactor}.
The resulting bound for the product is
\[
 \mathcal D_n(x,y)\exp\Bigl(\sum_{k=1}^n|\operatorname{Re}\gamma_k|\Bigr)
 \prod_{j=1}^m\left(1+\frac{|\gamma_{s_j}|}{2u_{d_j}}\right).
\]
The relative errors are indexed by the distinct right endpoints of
the gaps. Their sum therefore grows at most as $\kappa q^n(2t|L|+|v|)$
times a constant depending only on $a$, even when a gap is long and
its weight is small. Using $1+w\le e^w$ in the last product and
combining the two preceding sum estimates gives
\begin{equation}\label{eq:complexproduct}
 \left|\prod_{j=1}^n\bigl(1+e^{\gamma_j+2\pi i\ell_j z}\bigr)\right|
 \le\mathcal D_n(x,y)
   \exp\left(\frac{6t|L|+|v|}{\sin a}\,\kappa q^n\right)
\end{equation}
(empty products equal $1$).

Substituting \eqref{eq:complexproduct} into \eqref{eq:gaussianblock} and
completing the square in $v$ (via
$(4\pi t)^{-1/2}\int_{\R}e^{-v^2/(4t)+r|v|}\,dv\le 2e^{tr^2}$ for $r\ge0$)
gives
\[
 |B_{t,L,n}(z)|
 \le 2\mathcal D_n(x,y)
     \exp\left(-tL^2+\frac{6t|L|\kappa q^n}{\sin a}
               +\frac{\kappa^2q^{2n}t}{\sin^2a}\right)
 \le 2e^{19/\sin^2a}\,\mathcal D_n(x,y)\,e^{-tL^2/2},
\]
where we used $\kappa q^n\sqrt t\le1$ and
$\frac{6}{\sin a}(t^{1/2}|L|)(\kappa q^n\sqrt t)\le \frac{1}{2}tL^2+\frac{18}{\sin^2a}$.
Finally, each nonzero $L\in\mathcal L_n$ with highest digit $n+k$
($k\ge1$) satisfies
$t^{1/2}|L|\ge\frac{1}{2}\kappa q^{n+k}\sqrt t>\frac{1}{2}q^{k-1}$ by
\eqref{eq:heatfrequencylower}, so $tL^2/2>q^{2(k-1)}/8$. The digit at $n+k$ is fixed and the $k-1$ digits between $n$ and
$n+k$ are free. Thus there are $2^{k-1}$ such tails. Accordingly, including $L=0$, our earlier tail estimate gives
$\sum_{L\in\mathcal L_n}e^{-tL^2/2}<3$. Summing over $L\in\mathcal L_n$
proves \eqref{eq:heatmajorant} with $C_H=6e^{19/\sin^2a}$, which also
covers $t>\kappa^{-2}$ since $C_H>3$ and $\mathcal D_0=1$.
\end{proof}

\begin{proof}[Proof of Theorem~\ref{thm:heat} for heat sums]
Write $\mu=\mu_{q,\{0,b\}}$ and $K=K_{q,b}$. Since $0\in\Gamma^\sigma$,
orthonormality and the uniform convergence of $H_t^\sigma(x,y)$ from
Lemma~\ref{lem:heatkernel} yield the mass identity
\[
 \int_K H_t^\sigma(x,y)\,d\mu(y)=1.
\]

Put $n=n(t)$. By Lemma~\ref{lem:heatkernel} and the cylinder mismatch
decomposition leading to \eqref{eq:dom}, we have
\begin{equation}\label{eq:heatdom}
 |T_t^\sigma f|
 \le C_H\int_K\mathcal D_n(x,y)|f(y)|\,d\mu(y)
 \le C_H\left(E_n|f|+\sum_{r=1}^n\beta_rV_n^{(r)}|f|\right)
\end{equation}
(where the sum is empty and $E_0|f|=\norm{f}_1$ when $n=0$).
Using the kernel majorant and applying the cylinder estimate for
$\mathcal D_n$ to $f\equiv1$, we obtain, for every $x\in K$,
\[
 \int_K|H_t^\sigma(x,y)|\,d\mu(y)
 \le C_H\int_K\mathcal D_n(x,y)\,d\mu(y)
 \le C_H\left(1+\sum_{r=1}^n\beta_r\right)
 \le C_HM.
\]
Since $H_t^\sigma(y,x)=\overline{H_t^\sigma(x,y)}$, the Schur--H\"older
argument in Theorem~\ref{thm:main}(ii) yields
\[
 \sup_{t>0}\norm{T_t^\sigma}_{L^p(\mu)\to L^p(\mu)}
 \le C_HM\qquad(1\le p\le\infty).
\]

Moreover, for $n(t)\ge k$ and $x=\pi_b(\omega)$, any $y\notin\pi_b(C_k(\omega))$
has first mismatch $s_1\le k$, so $r=n(t)-s_1+1\ge n(t)-k+1$. The same
cylinder decomposition gives the off-cylinder localization
\begin{equation}\label{eq:heatlocalization}
 \int_{y\notin\pi_b(C_k(\omega))}|H_t^\sigma(x,y)|\,d\mu(y)
 \le C_H\sum_{r=n(t)-k+1}^{n(t)}\beta_r
 \le C_HT_{n(t)-k}.
\end{equation}
Since $n(t)\to\infty$ as $t\downarrow0$ and $T_m\to0$ by
Lemma~\ref{lem:renewal}, the right-hand side vanishes as $t\downarrow0$
for each fixed $k$.

Combining the mass identity, the row bound $C_HM$, and
\eqref{eq:heatlocalization}, the argument of
Proposition~\ref{prop:complete} and Theorem~\ref{thm:main}(i) gives
\[
 |T_t^\sigma f(x)-f(x)|
 \le C_HM\varepsilon+2C_H\norm{f}_\infty T_{n(t)-k}
 \qquad(n(t)\ge k),
\]
proving convergence at every continuity point of a bounded representative
and uniform convergence on $C(K)$.

Taking the supremum over $t>0$ in \eqref{eq:heatdom} (noting that
$t\mapsto T_t^\sigma f(x)$ is continuous on $(0,\infty)$, so $T_*^\sigma f$
is measurable), Doob's maximal inequality (with $n=0$ included) and
Lemmas~\ref{lem:terminal} and~\ref{lem:sum} give the weak-type $(1,1)$
estimate \eqref{eq:heatweakmain}. Marcinkiewicz interpolation with the
$L^\infty$ bound yields $L^p(\mu)$ boundedness of $T_*^\sigma$ for
$1<p<\infty$. Finally, by the density arguments in
Theorem~\ref{thm:main}(ii)--(iii), uniform convergence on $C(K)$, the
uniform $L^p$ operator bounds, and \eqref{eq:heatweakmain} imply strong
$L^p$ convergence for $1\le p<\infty$ and $\mu$-almost-everywhere
convergence for every $f\in L^1(\mu)$.
\end{proof}

\begin{proof}[Proof of Theorem~\ref{thm:heat} for Poisson sums]
For $s>0$, define the probability measure $\nu_s$ on $(0,\infty)$ by
\[
 d\nu_s(u)=\frac{s}{2\sqrt\pi}u^{-3/2}e^{-s^2/(4u)}\,du\quad(u>0).
\]
We use the subordination identity
\begin{equation}\label{eq:subordination}
 \int_0^\infty e^{-u\lambda^2}\,d\nu_s(u)=e^{-s|\lambda|}
 \qquad(\lambda\in\R).
\end{equation}
For $\lambda=0$, the substitution $v=s/(2\sqrt u)$ gives
$\int_0^\infty d\nu_s(u)=\frac{2}{\sqrt\pi}\int_0^\infty e^{-v^2}\,dv=1$.
For $\lambda\ne0$, the same substitution yields
\[
 \int_0^\infty e^{-u\lambda^2}\,d\nu_s(u)
 =\frac{2}{\sqrt\pi}J\left(\frac{s|\lambda|}{2}\right),
 \qquad
 J(\alpha):=\int_0^\infty e^{-v^2-\alpha^2/v^2}\,dv\quad(\alpha>0).
\]
On each compact subinterval of $\alpha>0$, the differentiated
integrand has an integrable majorant, both at zero and at infinity.
Differentiation under the integral sign, followed by $v=\alpha/w$, gives
$J'(\alpha)=-2J(\alpha)$; since $J(\alpha)\to J(0)=\sqrt\pi/2$ as $\alpha\downarrow0$, we
obtain $J(\alpha)=\frac{\sqrt\pi}{2}e^{-2\alpha}$, proving \eqref{eq:subordination}.

By \eqref{eq:heatfrequencylower}, $\sum_{\lambda\in\Gamma^\sigma}e^{-s|\lambda|}<\infty$
for every $s>0$, so $P_s^\sigma(x,y)$ converges absolutely and uniformly on
$K\times K$. The interchange of the sum and the $u$-integral is justified by
\[
 \int_0^\infty\sum_{\lambda\in\Gamma^\sigma}e^{-u\lambda^2}
 \,d\nu_s(u)=\sum_{\lambda\in\Gamma^\sigma}e^{-s|\lambda|}<\infty.
\]
For $f\in L^1(\mu)$, the same bound multiplied by $\|f\|_1$
justifies the additional integration against $f$. Thus Fubini's theorem gives
\begin{equation}\label{eq:poissonfromheat}
 P_s^\sigma(x,y)
 =\int_0^\infty H_u^\sigma(x,y)\,d\nu_s(u),
 \qquad
 Q_s^\sigma f(x)
 =\int_0^\infty T_u^\sigma f(x)\,d\nu_s(u)\quad(f\in L^1(\mu)).
\end{equation}
Since $\nu_s$ is a probability measure and $\sup_{u>0}\norm{T_u^\sigma}_{L^p\to L^p}\le C_HM$,
Minkowski's integral inequality gives
\begin{equation}\label{eq:poissonmaxheat}
 Q_*^\sigma f\le T_*^\sigma f,
 \qquad
 \norm{Q_s^\sigma}_{L^p(\mu)\to L^p(\mu)}\le C_HM
 \qquad(1\le p\le\infty).
\end{equation}

For any $\delta>0$,
\[
 \nu_s([\delta,\infty))
 \le\frac{s}{2\sqrt\pi}\int_\delta^\infty u^{-3/2}\,du
 =\frac{s}{\sqrt{\pi\delta}}\longrightarrow0
 \qquad(s\downarrow0).
\]
Let $x\in K$ be a continuity point of a bounded representative of $f$.
Splitting the integral in \eqref{eq:poissonfromheat} over $(0,\delta)$
and $[\delta,\infty)$ gives
\[
 |Q_s^\sigma f(x)-f(x)|
 \le\sup_{0<u<\delta}|T_u^\sigma f(x)-f(x)|
    +(C_HM+1)\norm{f}_\infty\nu_s([\delta,\infty)).
\]
Here $|f(x)|\le\norm{f}_\infty$ by continuity at $x$ and full support
of $\mu$. Letting $s\downarrow0$ and then $\delta\downarrow0$ gives
$Q_s^\sigma f(x)\to f(x)$ by the heat convergence at $x$. If
$f\in C(K)$, taking the supremum over $x\in K$ in the same estimate
and using uniform heat convergence gives uniform Poisson convergence.
Finally, \eqref{eq:poissonmaxheat} and the heat
maximal bounds \eqref{eq:heatweakmain} yield the weak-type $(1,1)$ and
$L^p(\mu)$ ($1<p<\infty$) bounds for $Q_*^\sigma$; strong $L^p$ convergence
($1\le p<\infty$) and $\mu$-almost-everywhere convergence on $L^1(\mu)$
follow by the same $C(K)$-density arguments as in Theorem~\ref{thm:main}.
\end{proof}

\begin{remark}[Heat scale and spectral interpretation]\label{rem:heatscope}
For fixed $q,b,\tau$, the scale in \eqref{eq:heatmajorant} satisfies
\[
 n(t)=\frac{\log(1/t)}{2\log q}
      -\frac{\log\kappa}{\log q}+O(1)
 \qquad(t\downarrow0).
\]
Thus $t\kappa^2q^{2n(t)}\asymp1$, with the factor $1/2$ arising
from the square in the heat multiplier.

On the prescribed exponential basis, define $Ae_\lambda=\lambda^2e_\lambda$
with domain
\[
 \left\{f\in L^2(\mu):
   \sum_{\lambda\in\Gamma^\sigma}\lambda^4|\widehat f(\lambda)|^2<\infty\right\}.
\]
Then $A$ is nonnegative and self-adjoint, and $T_t^\sigma=e^{-tA}$ on $L^2(\mu)$.
\end{remark}

\section{Corollaries and examples}\label{sec:corollaries}
The following corollaries identify the measures, frequency sets, and
sufficient conditions in the results discussed in the introduction. The
recovery statements concern the specified level sums. In every corollary,
norm convergence means strong convergence in $L^s$ for $1\le s<\infty$;
almost-everywhere convergence holds for every $L^1$ function. The heat
and physical-frequency Poisson conclusions of Theorem~\ref{thm:heat} hold
in the fixed-multiplier corollaries as well. No strong $L^\infty$
convergence for all bounded measurable functions is asserted. The
examples below use positive bases for comparison with the earlier
sufficient conditions; their spectral and summation conclusions also hold
for the corresponding negative-base measures with the same frequency sets.

\begin{corollary}[Comparison with \cite{AJ26}, Theorem 1.2]\label{cor:aj12}
Let $R>d>0$ be integers and $\tau$ a positive odd integer with
$\tau R/(2d)\in\mathbb N$. Suppose
\begin{equation}\label{eq:aj12c}
 \tau<R-1,\qquad
 \sum_{k=0}^{\infty}\sin\left(\frac{\tau\pi}{2(R-1)R^k}\right)<1.
\end{equation}
Then the all-positive sets
\[
 F_n=\left\{\frac{\tau}{2d}\sum_{j=1}^nR^j\varepsilon_j:
                                  \varepsilon_j\in\{0,1\}\right\}
\]
generate a spectrum of $\mu_{R,\{0,d\}}$, and all conclusions of
Theorem~\ref{thm:main} hold for their level sums. This includes every
convergence case of \cite[Theorem~1.2]{AJ26}.
\end{corollary}
\begin{proof}
Integrality of $\tau R/(2d)$ and oddness of $\tau$ imply that $R$ is even.
Condition \eqref{eq:aj12c} excludes $R=2$, so $R\ge4$. Apply
Theorem~\ref{thm:main} with $q=R$, $b=d$ and $\sigma_j=1$.
The earlier uniform and norm hypothesis is $c<1$, which implies
\eqref{eq:aj12c} by Remark~\ref{rem:range}. The earlier pointwise
hypothesis $e<1$ implies $c=R^{-1}+e/2<1$, so it is also included.
\end{proof}

\begin{corollary}[Comparison with \cite{AJ26}, Theorem 4.3]\label{cor:aj43}
Let $\ell\ge0$, $p'\ge1$ and $d'\ge1$ be integers, with $d'$ odd and
$Q=2^{\ell+1}p'\ge4$. Set $d=2^\ell d'$. For a fixed sign sequence put
\[
 F_n^\sigma=\left\{p'\sum_{j=0}^{n-1}\sigma_{j+1}Q^j\varepsilon_j:
                                      \varepsilon_j\in\{0,1\}\right\}.
\]
If
\begin{equation}\label{eq:aj43c}
 d'<Q-1,\qquad
 \sum_{k=0}^{\infty}\sin\left(\frac{d'\pi}{2(Q-1)Q^k}\right)<1,
\end{equation}
their union is a spectrum of $\mu_{Q,\{0,d\}}$ and all conclusions of
Theorem~\ref{thm:main} hold. The additional restriction $d'<2p'$ in the
earlier manuscript is unnecessary here.
\end{corollary}
\begin{proof}
Take $q=Q$, $b=2^\ell d'$ and $\tau=d'$. Then
$\tau q/(2b)=p'$, so the level sets agree. To recover the earlier theorem,
impose $d'<2p'$ and take all signs positive. Its uniform and norm
hypotheses are equivalent to
\[
 d'<\frac{2(Q-1)^2}{\pi Q},
\]
that is, $c<1$, which implies \eqref{eq:aj43c}. Its pointwise hypothesis
$Q>d'\pi+1$ gives $e<1$ and hence $c<1$.
\end{proof}

\begin{example}[Real frequencies and the normalization of the digit]
For $\mu_{6,\{0,2\}}$ choose $\tau=1$. The frequency sets are
\[
 F_n=\left\{\frac32\sum_{j=0}^{n-1}6^j\varepsilon_j:
                  \varepsilon_j\in\{0,1\}\right\},
 \qquad c=\frac16+\frac\pi{10}<1.
\]
All three convergence conclusions hold. The frequencies need not be integral, as required in \cite{AJ26}.
Here the convergence assertions also follow by affine normalization
of the canonical system.
\end{example}

\begin{corollary}[Comparison with \cite{FTW22}, Proposition 5.2 and Corollary 5.3]\label{cor:ftw53}
Let $P\ge4$ and $0<d<P$ be integers. Write $d=2^\ell d'$ with $d'$ odd,
and assume that $(P^{-1}\{0,d\},L)$ is compatible for a two-element set
$L\subset\mathbb Z$. For a fixed sign sequence define
\begin{equation}\label{eq:ftwfreq}
 F_n^\sigma=\left\{\frac1{2^{\ell+1}}
       \sum_{j=1}^n\sigma_jP^j\varepsilon_j:
                               \varepsilon_j\in\{0,1\}\right\}.
\end{equation}
Set $a_P=d'\pi/[2(P-1)]$. If
\begin{equation}\label{eq:ftwnew}
 0<a_P<\frac\pi2,\qquad
 \sum_{k=0}^{\infty}\sin(a_PP^{-k})<1,
\end{equation}
their union is a spectrum of $\mu_{P,\{0,d\}}$ and all conclusions of
Theorem~\ref{thm:main} hold. In particular, every convergence case of
\cite[Corollary~5.3]{FTW22} is included. Elementary sufficient tests are
$\sin a_P+a_P/(P-1)<1$ with $a_P<\pi/2$, or $P\ge d'+1+2\sqrt{d'/3}$.
\end{corollary}
\begin{proof}
Write $L=\{u,v\}$. Compatibility means $2d(u-v)/P\in 2\mathbb Z+1$, so
comparing powers of $2$ shows that $2^{\ell+1}$ divides $P$; in
particular, $P$ is even. Applying Theorem~\ref{thm:main} with $q=R=P$,
$b=d$ and $\tau=d'$ gives $\tau/(2b)=2^{-(\ell+1)}$ (hence
$\Gamma_n^\sigma=F_n^\sigma$) and $a=a_P$, which proves the spectrality
and convergence assertions. The final sufficient tests follow from
Remark~\ref{rem:range} and Proposition~\ref{prop:conditiontests}.

To verify the inclusion of \cite[Corollary~5.3]{FTW22}, observe that the
linear condition $P^{-1}+a_P<1$ is equivalent to
\[
 d'<\frac{2(P-1)^2}{\pi P},
 \qquad\text{that is,}\qquad
 d=2^\ell d'<\frac{2^{\ell+1}(P-1)^2}{\pi P}.
\]
In \cite[Corollary~5.3]{FTW22}, the uniform and $L^p$-norm convergence
hypotheses are $d<\frac{2(P-1)^2}{\pi P}$ when $d$ is odd ($\ell=0$) and
$d<\frac{4(P-1)^2}{\pi P}$ when $d$ is even ($\ell\ge1$); since
$2^{\ell+1}\ge4$ for $\ell\ge1$, both imply $P^{-1}+a_P<1$. The
almost-everywhere convergence hypotheses in \cite[Corollary~5.3]{FTW22}
are $d<\frac{P-1}{\pi}$ when $\ell=0$ and $d<\frac{2(P-1)}{\pi}$ when
$\ell\ge1$. Since $P\ge4$, we have $2(1-P^{-1})\ge\frac{3}{2}>1$ and
hence
\[
 \frac{P-1}{\pi}<\frac{2(P-1)^2}{\pi P} \quad(\ell=0),
 \qquad
 \frac{2(P-1)}{\pi}
 <2^\ell(1-P^{-1})\frac{2(P-1)}{\pi}
 =\frac{2^{\ell+1}(P-1)^2}{\pi P} \quad(\ell\ge1).
\]
Thus every convergence hypothesis of \cite[Corollary~5.3]{FTW22} implies
$P^{-1}+a_P<1$, which in turn implies \eqref{eq:ftwnew} by
Remark~\ref{rem:range}.
\end{proof}

\begin{remark}\label{rem:ftwprecise}
In the original even-digit range, $d\le P-2$ and
\[
 4(P-1)^2-\pi P(P-2)=(4-\pi)P(P-2)+4>0,
\]
so $d<\frac{4(P-1)^2}{\pi P}$ holds automatically for all even $P\ge4$.
New uniform and norm cases should therefore not be inferred there merely
by comparing real thresholds. Example~\ref{ex:q6tau3}, with odd $d=3$
and $P=6$, supplies an actual additional case for all three convergence
conclusions. In the stationary normalization of
\cite[Theorem~5.4]{FTW22}, the uniform and norm hypothesis is $c<1$ and
the pointwise hypothesis is $e<1$. Our nonlinear condition covers
parameters with $c\ge1$, as well as the endpoint range $c<1\le e$
illustrated below.
\end{remark}

\begin{example}[A scaled endpoint beyond the linear condition]\label{ex:q6tau3}
Take $q=R=6$, $b=3$, and $\tau=3$. The frequency sets are
\[
 \Gamma_n^\sigma=\left\{3\sum_{j=0}^{n-1}
               \sigma_{j+1}6^j\varepsilon_j:
                         \varepsilon_j\in\{0,1\}\right\}.
\]
The linear conditions in \cite{AJ26,FTW22} fail, since
\[
 c=\frac16+\frac{3\pi}{10}>\frac{16}{15}>1.
\]
However, $q=6=|\tau|+1+2\sqrt{|\tau|/3}$, so
Proposition~\ref{prop:conditiontests} verifies \eqref{eq:condition}
directly. More explicitly, $a=3\pi/10<\pi/2$ and the bound established
there is
\[
 \eta\le\theta
       =\frac{1+\sqrt5}{4}+\frac{3\pi}{50}<\frac{699}{700}<1.
\]
Thus the signed systems are complete, their maximal operators are weak
$(1,1)$, and their level sums converge almost everywhere for every
$L^1(\mu_{6,\{0,3\}})$ function. Uniform convergence for continuous
functions and strong $L^p$ convergence for $1\le p<\infty$ also hold. The
$L^p$ operator norms are less than $700$. Theorem~\ref{thm:heat} also
gives all these convergence conclusions for the heat and
physical-frequency Poisson sums, for every choice of signs. For this odd
digit, \cite[Corollary~5.3]{FTW22} requires $3<25/(3\pi)$ for uniform and
norm convergence and $3<5/\pi$ for almost-everywhere convergence; both
inequalities fail. The corresponding stationary hypotheses in their
Theorem~5.4 and in \cite[Theorems~1.2 and~4.3]{AJ26} also fail. Thus this example extends both the uniform and norm convergence
range and the range of the endpoint estimate.
\end{example}

\begin{example}[An odd-digit endpoint improvement]\label{ex:oddnew}
Take $P=8$, $d=3$, $\ell=0$ and $d'=3$. Compatibility holds with
$L=\{0,4\}$, since $d\cdot4/P=3/2$. The frequency sets in
Corollary~\ref{cor:ftw53} are
\[
 F_n^\sigma=\left\{4\sum_{j=0}^{n-1}\sigma_{j+1}8^j\varepsilon_j:
                  \varepsilon_j\in\{0,1\}\right\}.
\]
Here
\[
 c=\frac18+\frac{3\pi}{14}<1,
 \qquad e=\frac{3\pi}{7}>1.
\]
Consequently the maximal operator is weak $(1,1)$ and every
$L^1(\mu_{8,\{0,3\}})$ function has almost-everywhere convergence along
these levels. The odd-digit endpoint hypothesis in
\cite[Corollary~5.3]{FTW22} would require $3<7/\pi$, which is false.
Their stationary Theorem~5.4 also requires $e<1$, so this example is
beyond its stated endpoint sufficient condition. Taking all signs
positive also gives a case beyond \cite[Theorems~1.2 and~4.3]{AJ26},
while still satisfying all their integer-frequency assumptions. Uniform
and norm convergence in this example already follow from the earlier
estimates; the additional assertion is the endpoint maximal bound and its
$L^1$ consequence.
\end{example}

\begin{example}[An even-digit endpoint improvement]\label{ex:evennew}
Take $P=8$, $d=6$, $\ell=1$ and $d'=3$. Now $L=\{0,2\}$ is compatible and
\[
 F_n^\sigma=\left\{2\sum_{j=0}^{n-1}\sigma_{j+1}8^j\varepsilon_j:
                  \varepsilon_j\in\{0,1\}\right\}.
\]
Here again $c=1/8+3\pi/14<1$ and $e=3\pi/7>1$.
Corollary~\ref{cor:ftw53} therefore gives the endpoint conclusion,
whereas the even-digit condition in \cite[Corollary~5.3]{FTW22} would
require $6<14/\pi$, which is false. The stationary general endpoint
condition $e<1$ also fails. For the all-positive signs, this is
Corollary~\ref{cor:aj43} with $p'=2$, $d'=3$, $\ell=1$, and so it
also lies beyond the endpoint range in \cite[Theorem~4.3]{AJ26}.
\end{example}

\begin{corollary}[Recovery of \cite{TW26}, Theorem 1.3]\label{cor:tw13}
Let $\nu=\mu_{4,\{-1,1\}}$ and set
\[
 F_n^\sigma=\left\{\sum_{j=0}^{n-1}
            \sigma_{j+1}4^j\varepsilon_j:\varepsilon_j\in\{0,1\}\right\}.
\]
Their union is a spectrum of $\nu$. The level maximal operator is weak
$(1,1)$ and the level sums converge almost everywhere for every
$f\in L^1(\nu)$. For all-positive signs these are the conclusions of
\cite[Theorem~1.3]{TW26}.
\end{corollary}
\begin{proof}
Take $q=R=4$, $b=2$ and $\tau=1$. Then $a=\pi/6$ and
$\eta\le2\pi/9<1$. The identity
\[
 \mu_{4,\{0,2\}}=T_\#\nu,\qquad T(x)=x+\frac13,
\]
and Lemma~\ref{lem:affine} transfer the result without changing frequencies.
\end{proof}
The all-positive conclusion is Tang--Wu's canonical endpoint theorem.
Theorem~\ref{thm:main} extends its terminal-digit argument to the nonlinear
parameter range \eqref{eq:condition}.

\begin{example}[Signed levels on the quarter Cantor measure]\label{ex:signedquarter}
In Corollary~\ref{cor:tw13} take $\sigma_j=(-1)^{j-1}$. Then
\[
 F_n^\sigma=\left\{\sum_{j=0}^{n-1}(-4)^j\varepsilon_j:
                    \varepsilon_j\in\{0,1\}\right\}.
\]
The union is unbounded both above and below, so it is not a translate or
reflection of the all-positive canonical spectrum. Its level maximal
operator is weak $(1,1)$ and the level sums converge almost everywhere for every $L^1$ function. Tang--Wu's stated canonical theorem is the all-positive
case. This example illustrates the signed-system scope of the level
theorem; the technique producing that endpoint estimate remains an
extension of their method. Theorem~\ref{thm:heat} also gives heat and
physical-frequency Poisson convergence for this spectrum, although it is
unbounded in both directions. The latter assertion follows from Gaussian
block estimates and subordination, rather than a product formula for
$e^{-s|\lambda|}$.
\end{example}

\begin{corollary}[Bounded level-dependent odd multipliers]\label{cor:nonlinearoddsequence}
Let $R$ be an even integer with $q=|R|\ge4$, and let
$b\in\mathbb R\setminus\{0\}$. Let $(t_j)_{j\ge1}$ be any sequence of
nonzero odd integers with $T=\sup_j|t_j|<\infty$, and set
\[
 F_n=\left\{\frac1{2b}\sum_{j=1}^n t_jq^j\varepsilon_j:
                                      \varepsilon_j\in\{0,1\}\right\}.
\]
If \eqref{eq:condition} holds with $a=T\pi/[2(q-1)]$, then
$\bigcup_{n\ge1}F_n$ is a spectrum of $\mu_{R,\{0,b\}}$. The level,
heat, and Poisson sums satisfy the corresponding conclusions of
Theorems~\ref{thm:main} and~\ref{thm:heat}, with constants uniform over
sequences with the same bound $T$. By Proposition~\ref{prop:conditiontests},
the condition $q\ge T+1+2\sqrt{T/3}$ suffices. In particular, for $q=6$
the conclusions hold for any choice $t_j\in\{-3,-1,1,3\}$.
\end{corollary}
\begin{proof}
By Lemma~\ref{lem:affine}, it suffices to consider $R=q$.
If two digit strings first differ at $k$, their frequency difference
satisfies $bq^{-k}(\lambda-\lambda')=(\pm t_k+qz)/2$ for an integer $z$.
Its numerator is odd, so the frequencies are distinct and the $k$-th
Fourier factor vanishes. This proves orthonormality. In the factored
Dirichlet kernel the factor at a mismatch $s$ has an odd current phase
and a tail bounded by $T$ in place of $|\tau|$. Hence
\eqref{eq:mismatch} and the remainder of the level-sum proof are unchanged.
For the heat estimate put $\kappa=T/(2|b|)$ and replace the factor $1/2$
in \eqref{eq:heatfrequencylower} by $h_T=T^{-1}-(q-1)^{-1}>0$.
Positivity follows from $a<\pi/2$, which implies $T<q-1$.
A nonzero frequency with highest digit $m$ satisfies
\[
 |\lambda|\ge\frac1{2|b|}
          \left(q^m-T\sum_{j<m}q^j\right)
            \ge\kappa h_Tq^m,
\]
and each digit frequency has modulus at most $\kappa q^j$.
The Gaussian block proof uses only these two bounds and the mismatch
estimate, with the tail sum bound $3$ replaced by
\[
 1+\sum_{\ell\ge1}2^{\ell-1}e^{-h_T^2q^{2(\ell-1)}/2}<\infty.
\]
The resulting constants depend on $q,T$ only. Subordination proves the
Poisson assertions.
\end{proof}

We next separate completeness from the analytic bounds needed for norm
reconstruction. The following two propositions are consequences of the
uniform boundedness principle and density; they apply also outside
\eqref{eq:condition} and are not asserted as new arithmetic criteria.

\begin{proposition}[A criterion for norm reconstruction]\label{prop:normcriterion}
Let $q\ge4$ be even, $b\ne0$, $R\in\{q,-q\}$, let $\tau$ be a nonzero
odd integer, and fix a sign sequence $\sigma$. Put
$\mu=\mu_{R,\{0,b\}}$, $K=\supp\mu$ and $\Gamma=\Gamma^\sigma$.
Choose one of the following families:
\[
 U_\alpha=S_n^\sigma\ (n\ge1),\qquad
 U_\alpha=T_t^\sigma\ (0<t\le1),\qquad
 U_\alpha=Q_s^\sigma\ (0<s\le1).
\]
Their kernels are respectively $D_n^\sigma(x-y)$,
$H_t^\sigma(x,y)$ and $P_s^\sigma(x,y)$; write the chosen kernel as
$K_\alpha(x,y)$ and define
\begin{equation}\label{eq:Lebesguecriterion}
 \mathcal L_U=\sup_\alpha\max_{x\in K}
                  \int_K|K_\alpha(x,y)|\,d\mu(y).
\end{equation}
The relevant limit is $n\to\infty$, $t\downarrow0$ or $s\downarrow0$.
Then the following statements are equivalent:
\begin{enumerate}[label=\textup{(\roman*)},leftmargin=*]
\item $U_\alpha f\to f$ in $L^1(\mu)$ for every $f\in L^1(\mu)$;
\item $E(\Gamma)$ is complete in $L^2(\mu)$ and $\mathcal L_U<\infty$;
\item for every $1\le p<\infty$ and every $f\in L^p(\mu)$,
      $U_\alpha f\to f$ in $L^p(\mu)$.
\end{enumerate}
These equivalences hold for each chosen family separately, without
\eqref{eq:condition}.
\end{proposition}
\begin{proof}
The frequency lower bound \eqref{eq:heatfrequencylower} uses only that $q\ge4$ is even and $\tau$ is odd. Since $2^{m-1}$ frequencies have highest nonzero digit $m\ge1$, the heat and Poisson kernel series converge absolutely and uniformly on $K\times K$ for every positive time, and uniformly when time ranges over a compact subinterval of $(0,\infty)$. All three kernels are continuous and Hermitian:
$K_\alpha(y,x)=\overline{K_\alpha(x,y)}$.

For a continuous Hermitian kernel $K_\alpha$ one has
\begin{equation}\label{eq:kerneloperatorequality}
 \|U_\alpha\|_{1\to1}=\|U_\alpha\|_{\infty\to\infty}
 =\|U_\alpha\|_{C(K)\to C(K)}
 =\max_{x\in K}\int_K|K_\alpha(x,y)|\,d\mu(y).
\end{equation}
Indeed, integration and Hermitian symmetry give the upper bounds. If
$x_0$ attains the maximum, the continuous functions
\[
 f_\varepsilon(y)=
 \frac{\overline{K_\alpha(x_0,y)}}
 {\sqrt{|K_\alpha(x_0,y)|^2+\varepsilon^2}},\qquad
 \|f_\varepsilon\|_\infty\le1,
\]
give the reverse bound on $C(K)$ by dominated convergence. Since
$\supp\mu=K$, the essential supremum of a continuous function equals its
maximum, giving the $L^\infty$ lower bound. The adjoint of the integral
operator on $L^1$ has the same Hermitian kernel on $L^\infty$; duality
gives the $L^1$ equality.

Assume (i). For the level sums, the uniform boundedness principle gives
$\sup_n\|S_n^\sigma\|_{1\to1}<\infty$. For either positive-time family,
convergence at zero bounds $\|U_\alpha f\|_1$ near zero for each fixed
$f$. On compact time intervals away from zero the absolute kernel
convergence gives operator bounds. Thus the same principle and
\eqref{eq:kerneloperatorequality} yield $\mathcal L_U<\infty$.
If $E(\Gamma)$ is incomplete, choose a nonzero $g\in L^2(\mu)$ orthogonal
to every $e_\lambda$, $\lambda\in\Gamma$. Since $\mu$ is a probability
measure, $g\in L^1(\mu)$, but $U_\alpha g=0$, contradicting (i).
This proves (ii).

Assume (ii). Completeness and Parseval's identity give $L^2$ convergence
for all three families: their multipliers are bounded by one and tend
to one at every fixed frequency. Since $\|v\|_1\le\|v\|_2$, convergence
holds in $L^1$ for $L^2$ inputs. Density of $L^2$ in $L^1$, together
with the uniform $L^1$ bound in \eqref{eq:kerneloperatorequality}, proves
(i). The same equality and interpolation give uniform $L^p$ operator
bounds. For $1\le p\le2$, use $L^2$ density and $L^2$ convergence.
For $p>2$ and bounded $f$, the differences $v_\alpha=U_\alpha f-f$
are uniformly bounded in $L^\infty$ and satisfy
\[
 \|v_\alpha\|_p^p\le
 \|v_\alpha\|_\infty^{p-2}\|v_\alpha\|_2^2\longrightarrow0.
\]
Bounded functions are dense in $L^p$ for $p<\infty$, which proves (iii).
Finally (iii) implies (i).
\end{proof}

\begin{proposition}[Uniform reconstruction]\label{prop:uniformcriterion}
With the notation of Proposition~\ref{prop:normcriterion}, let
\[
 A_\Gamma=\overline{\operatorname{span}E(\Gamma)}^{\,C(K)}.
\]
For each of the three families separately, the following are equivalent:
\begin{enumerate}[label=\textup{(\roman*)},leftmargin=*]
\item $\|U_\alpha f-f\|_{C(K)}\to0$ for every $f\in C(K)$;
\item $\mathcal L_U<\infty$ and $A_\Gamma=C(K)$.
\end{enumerate}
Moreover, $A_\Gamma=C(K)$ if and only if the only finite complex Borel
measure $\nu$ on $K$ satisfying $\int_K e_\lambda\,d\nu=0$ for every
$\lambda\in\Gamma$ is the zero measure.
\end{proposition}
\begin{proof}
Every output $U_\alpha f$ belongs to $A_\Gamma$: this is immediate for
the finite level sums and follows from absolute uniform convergence for
the heat and Poisson sums. Thus (i) forces $A_\Gamma=C(K)$. The uniform
boundedness principle, using the compact-time bounds away from zero when
needed, and \eqref{eq:kerneloperatorequality} imply
$\mathcal L_U<\infty$. Conversely, the operators converge to the identity
on each finite linear combination of the $e_\lambda$, by orthogonality
and convergence of their multipliers. Density and the uniform operator
bound prove (i). The final equivalence is the Hahn--Banach theorem and
the Riesz representation theorem for continuous linear functionals on
$C(K)$.
\end{proof}

Theorem~\ref{thm:main} supplies both kernel bounds and uniform density
under \eqref{eq:condition}. The criteria just proved do not turn that
sufficient condition into a necessary one, and neither criterion asserts
almost-everywhere convergence. The latter conclusion in our main
theorems uses their separate maximal estimates.

\begin{remark}[Odd multipliers and completeness]\label{rem:oddcomplete}
Let $\mu=\mu_{4,\{0,2\}}$ and
\[
 \Lambda_4=\left\{\sum_{j=0}^{m-1}4^j\varepsilon_j:
          m\ge1,\ \varepsilon_j\in\{0,1\}\right\}.
\]
For all-positive signs, \eqref{eq:freq} is $\tau\Lambda_4$. Although it is orthonormal for every odd $\tau$, it need not be complete. To see this directly for $\tau=3$, the Fourier product gives
\[
 \widehat\mu\bigl(4^k(2\ell+1)\bigr)=0
 \qquad(k\ge0,\ \ell\in\Z).
\]
If the base-four expansion of $\lambda\in\Lambda_4$ has $k$ trailing digits equal to one, then
\[
 \lambda=\frac{4^k-1}{3}+4^{k+1}m,\qquad
 3\lambda+1=4^k(1+12m),\qquad m\ge0.
\]
It follows that $\langle e_{-1},e_{3\lambda}\rangle_{L^2(\mu)}=\widehat\mu(3\lambda+1)=0$ for every $\lambda\in\Lambda_4$. Since $\|e_{-1}\|_2=1$, the system is incomplete. The hypothesis of Theorem~\ref{thm:main} excludes this example: for $q=4$ it allows only $\tau=\pm1$. Conversely, that hypothesis is not necessary for completeness. By \cite[Theorem~2.10]{DH16}, $p^k\Lambda_4$ is a spectrum for every prime $p>3$ and integer $k\ge1$. Such spectrality alone does not establish the convergence conclusions of our theorem.
For any odd $\tau$, the level sums of $f\in L^2(\mu)$ converge in $L^2$ to
the orthogonal projection of $f$ onto the closed span of the prescribed
system. This follows from Hilbert-space orthogonality without
\eqref{eq:condition}; the limit is $f$ for all $L^2$ functions precisely
when the system is complete. Failure of our sufficient condition is therefore
not a general divergence statement.
\end{remark}

\begin{corollary}[The finite cycle test for the quarter-Cantor measure]
\label{cor:finitecycles}
Let $\mu=\mu_{4,\{0,2\}}$, let $m$ be a positive odd integer, and take
the all-positive spectrum candidate $m\Lambda_4$. On the finite vertex
set $V_m=\{1,\ldots,\lfloor m/3\rfloor\}$, draw the edges
\[
 x\longrightarrow x/4\quad\text{if }4\mid x,
 \qquad
 x\longrightarrow(x+m)/4\quad\text{if }4\mid x+m.
\]
Then $m\Lambda_4$ is a spectrum of $\mu$ if and only if this directed
graph has no directed cycle.
\end{corollary}
\begin{proof}
By \cite[Theorem~1.4]{DH16}, completeness is equivalent to the absence
of nontrivial extreme cycles for $x\mapsto x/4$ and
$x\mapsto(x+m)/4$. By \cite[Lemma~2.1]{DH16}, all extreme cycle
points are integers in $[0,m/3]$. A cycle containing zero is trivial:
the only nonnegative predecessor of zero is zero. Every nontrivial
extreme cycle therefore gives a directed cycle on $V_m$.
Conversely, all graph vertices are integers, so the extreme condition
$|(1+e^{2\pi i2x})/2|=1$ holds at every vertex. Any directed cycle is
therefore a nontrivial extreme cycle. This proves the assertion, also
when $V_m$ is empty. This is the finite form of the known cycle test
described in \cite[Remark~2.2]{DH16}.
\end{proof}

For example, $m=3$ has the fixed point $1$. For $m=5$, the only vertex
is $1$ and there are no edges. For $m=17$, the only edges are
$3\to5$ and $4\to1$, so there is no cycle. For $m=85$ one has
$7\to23\to27\to28\to7$. Thus $5\Lambda_4$ and $17\Lambda_4$ are
complete, whereas $3\Lambda_4$ and $85\Lambda_4$ are not. Composite
multipliers can also be complete: $25\Lambda_4$ is a spectrum by
\cite[Theorem~2.10]{DH16}. These examples concern completeness only;
they give no endpoint convergence outside our sufficient range. In
particular, the level-sum divergence result for $17\Lambda_4$ in
\cite{PA23} does not by itself imply divergence of heat or Poisson sums.

\begin{remark}[The one-dimensional two-digit problem]\label{rem:scope}
The precise class considered here consists of equal-weight self-similar measures generated by two different real digits and a common real contraction ratio. For positive contraction ratio $\rho\in(0,1)$, affine normalization reduces the spectrality question to the Bernoulli convolutions of \cite{Dai12}; spectrality is equivalent to $\rho=1/q$ for an even integer $q\ge2$. A negative common ratio gives a translate of the corresponding positive-ratio measure by the digit-flip argument in Lemma~\ref{lem:affine}. The case $q=2$ is normalized Lebesgue measure on an interval. The singular spectral cases in this class are therefore exactly the affine images of the measures with even $q\ge4$.

For each of these singular measures, Corollary~\ref{cor:general} supplies an explicit spectrum whose level sums converge uniformly on continuous functions, strongly in $L^p$, $1\le p<\infty$, and almost everywhere on every $L^1$ function. More explicitly, for $B=\{b_0,b_1\}$ with $b_0\ne b_1$,
\[
 \mu_{R,B}=(T_h)_\#\mu_{R,\{0,b_1-b_0\}},\qquad
 h=\frac{b_0}{R-1},\qquad T_h(x)=x+h,
\]
and the translation leaves the frequencies unchanged. This proves the existence of a specified convergent basis throughout the singular class and answers \cite[Question~4.4]{AJ26}. For the canonical all-positive spectra, the conclusion also follows by combining \cite{Str06,TW26} with affine normalization. The nonlinear estimate concerns scaled signed systems satisfying \eqref{eq:condition}, including cases with $c\ge1$.

The result does not resolve convergence for all spectra of these measures.
Corollary~\ref{cor:finitecycles} records an existing completeness criterion
for the all-positive quarter-Cantor candidates, while
Propositions~\ref{prop:normcriterion} and~\ref{prop:uniformcriterion}
characterize reconstruction by analytic kernel and density conditions.
They do not give an explicit classification in terms of $q$ and $\tau$
of norm, uniform or almost-everywhere convergence. In particular,
\eqref{eq:condition} has not been proved necessary for those endpoint
conclusions. Although it is not necessary for completeness or $L^2$
reconstruction, as $5\Lambda_4$ shows, this observation alone does not
settle its necessity for the stronger conclusions. The example
$17\Lambda_4$ in \cite{PA23} shows that completeness does not ensure
level-sum almost-everywhere convergence for every $L^1$ function.
Nor do our conclusions concern all intermediate partial sums, arbitrary
reorderings, the interval case $q=2$, or unequal-weight self-similar
measures. The heat and Poisson assertions of Theorem~\ref{thm:heat}
concern the specified systems satisfying \eqref{eq:condition}, not
arbitrary spectra. For the canonical systems, they give the heat-kernel
estimates asked for in \cite[p.~343]{Str06}, with the heat scale made
explicit in Remark~\ref{rem:heatscope}. A classification of the
parameters for which the three families have uniformly bounded absolute
kernel integrals, and a comparison of their endpoint convergence ranges,
remain beyond the present results.
\end{remark}

\noindent{\bf Acknowledgments}

The authors used ChatGPT to assist with language editing, organization, and checking intermediate arguments. The authors are responsible for the mathematical content and the final version of the manuscript.

\medskip

\noindent{\bf Competing Interests}

The authors declare that they have no competing interests.


\begin{thebibliography}{99}
\raggedright
\bibitem{AJ26}
W.-H. Ai and Q.-K. Jiang, Convergence of mock Fourier series on some Cantor spectral measures,
submitted, version of June~24, 2026.
\bibitem{AFL19}
L.-X. An, X.-Y. Fu and C.-K. Lai,
On spectral Cantor--Moran measures and a variant of Bourgain's sum of sine problem,
\emph{Adv. Math.} \textbf{349} (2019), 84--124.
\href{https://doi.org/10.1016/j.aim.2019.04.014}{doi:10.1016/j.aim.2019.04.014}.
\bibitem{AL23}
L.-X. An and C.-K. Lai, Product-form Hadamard triples and its spectral self-similar measures,
\emph{Adv. Math.} \textbf{431} (2023), Paper No.~109257.
\href{https://doi.org/10.1016/j.aim.2023.109257}{doi:10.1016/j.aim.2023.109257}.
\bibitem{CM99}
E.~M. Coven and A. Meyerowitz, Tiling the integers with translates of one finite set,
\emph{J. Algebra} \textbf{212} (1999), 161--174.
\href{https://doi.org/10.1006/jabr.1998.7628}{doi:10.1006/jabr.1998.7628}.
\bibitem{Dai12}
X.-R. Dai, When does a Bernoulli convolution admit a spectrum?,
\emph{Adv. Math.} \textbf{231} (2012), 1681--1693.
\href{https://doi.org/10.1016/j.aim.2012.06.026}{doi:10.1016/j.aim.2012.06.026}.
\bibitem{Dai16}
X.-R. Dai, Spectra of Cantor measures,
\emph{Math. Ann.} \textbf{366} (2016), 1621--1647.
\href{https://doi.org/10.1007/s00208-016-1374-5}{doi:10.1007/s00208-016-1374-5}.
\bibitem{DHS14}
D.~E. Dutkay, D. Han and Q. Sun,
Divergence of the mock and scrambled Fourier series on fractal measures,
\emph{Trans. Amer. Math. Soc.} \textbf{366} (2014), 2191--2208.
\bibitem{DH16}
D.~E. Dutkay and J. Haussermann,
Number theory problems from the harmonic analysis of a fractal,
\emph{J. Number Theory} \textbf{159} (2016), 7--26.
\href{https://doi.org/10.1016/j.jnt.2015.07.009}{doi:10.1016/j.jnt.2015.07.009}.
\bibitem{DHL19}
D.~E. Dutkay, J. Haussermann and C.-K. Lai,
Hadamard triples generate self-affine spectral measures,
\emph{Trans. Amer. Math. Soc.} \textbf{371} (2019), 1439--1481.
\bibitem{DJ06}
D.~E. Dutkay and P.~E.~T. Jorgensen,
Iterated function systems, Ruelle operators, and invariant projective measures,
\emph{Math. Comp.} \textbf{75} (2006), 1931--1970.
\href{https://doi.org/10.1090/S0025-5718-06-01861-8}{doi:10.1090/S0025-5718-06-01861-8}.
\bibitem{FMM06}
B. Farkas, M. Matolcsi and P. M\'ora,
On Fuglede's conjecture and the existence of universal spectra,
\emph{J. Fourier Anal. Appl.} \textbf{12} (2006), 483--494.
\href{https://doi.org/10.1007/s00041-005-5069-7}{doi:10.1007/s00041-005-5069-7}.
\bibitem{FTW22}
Y.-S. Fu, M.-W. Tang and Z.-Y. Wen,
Convergence of mock Fourier series on generalized Bernoulli convolutions,
\emph{Acta Appl. Math.} \textbf{179} (2022), Paper No.~14.
\href{https://doi.org/10.1007/s10440-022-00500-2}{doi:10.1007/s10440-022-00500-2}.
\bibitem{Fug74}
B. Fuglede, Commuting self-adjoint partial differential operators and a group theoretic problem,
\emph{J. Funct. Anal.} \textbf{16} (1974), 101--121.
\bibitem{Hut81}
J.~E. Hutchinson, Fractals and self-similarity,
\emph{Indiana Univ. Math. J.} \textbf{30} (1981), 713--747.
\bibitem{IKT03}
A. Iosevich, N. Katz and T. Tao,
The Fuglede spectral conjecture holds for convex planar domains,
\emph{Math. Res. Lett.} \textbf{10} (2003), 559--569.
\href{https://doi.org/10.4310/MRL.2003.v10.n5.a1}{doi:10.4310/MRL.2003.v10.n5.a1}.
\bibitem{JP98}
P.~E.~T. Jorgensen and S. Pedersen,
Dense analytic subspaces in fractal $L^2$-spaces,
\emph{J. Anal. Math.} \textbf{75} (1998), 185--228.
\bibitem{KM06}
M.~N. Kolountzakis and M. Matolcsi,
Complex Hadamard matrices and the spectral set conjecture,
\emph{Collect. Math.}, Vol.~Extra (2006), 281--291.
\bibitem{Lab01}
I. \L{}aba, Fuglede's conjecture for a union of two intervals,
\emph{Proc. Amer. Math. Soc.} \textbf{129} (2001), 2965--2972.
\href{https://doi.org/10.1090/S0002-9939-01-06035-X}{doi:10.1090/S0002-9939-01-06035-X}.
\bibitem{Lab02}
I. \L{}aba, The spectral set conjecture and multiplicative properties of roots of polynomials,
\emph{J. London Math. Soc.} (2) \textbf{65} (2002), 661--671.
\href{https://doi.org/10.1112/S0024610702003149}{doi:10.1112/S0024610702003149}.
\bibitem{LW02}
I. \L{}aba and Y. Wang, On spectral Cantor measures,
\emph{J. Funct. Anal.} \textbf{193} (2002), 409--420.
\bibitem{LM22}
N. Lev and M. Matolcsi, The Fuglede conjecture for convex domains is true in all dimensions,
\emph{Acta Math.} \textbf{228} (2022), 385--420.
\href{https://doi.org/10.4310/ACTA.2022.v228.n2.a3}{doi:10.4310/ACTA.2022.v228.n2.a3}.
\bibitem{LMW22}
W. Li, J.~J. Miao and Z. Wang, Weak convergence and spectrality of infinite convolutions,
\emph{Adv. Math.} \textbf{404} (2022), Paper No.~108425.
\href{https://doi.org/10.1016/j.aim.2022.108425}{doi:10.1016/j.aim.2022.108425}.
\bibitem{PA23}
W.-Y. Pan and W.-H. Ai,
Divergence of mock Fourier series for spectral measures,
\emph{Proc. Roy. Soc. Edinburgh Sect. A} \textbf{153} (2023), 1818--1832.
\href{https://doi.org/10.1017/prm.2022.68}{doi:10.1017/prm.2022.68}.
\bibitem{Str00}
R.~S. Strichartz, Mock Fourier series and transforms associated with certain Cantor measures,
\emph{J. Anal. Math.} \textbf{81} (2000), 209--238.
\bibitem{Str06}
R.~S. Strichartz, Convergence of mock Fourier series,
\emph{J. Anal. Math.} \textbf{99} (2006), 333--353.
\href{https://doi.org/10.1007/BF02789451}{doi:10.1007/BF02789451}.
\bibitem{TW26}
M.-W. Tang and Z.-Y. Wu,
Almost everywhere convergence of mock Fourier series for the middle-fourth Cantor measure,
preprint, \href{https://arxiv.org/abs/2607.27796v2}{arXiv:2607.27796v2}, 2026.
\bibitem{Tao04}
T. Tao, Fuglede's conjecture is false in 5 and higher dimensions,
\emph{Math. Res. Lett.} \textbf{11} (2004), 251--258.
\href{https://doi.org/10.4310/MRL.2004.v11.n2.a8}{doi:10.4310/MRL.2004.v11.n2.a8}.
\bibitem{Zha26}
T. Zhang, Both directions of Fuglede's conjecture fail in dimension two,
preprint, \href{https://arxiv.org/abs/2607.15632v1}{arXiv:2607.15632v1}, 2026.
\end{thebibliography}
\end{document}